\documentclass[11pt]{amsart}
\newcommand{\E}{\mathcal E}
\numberwithin{equation}{section}
\newtheorem{theorem}{Theorem}[section]
\newtheorem{corollary}[theorem]{Corollary}
\newtheorem{lemma}[theorem]{Lemma}
\newtheorem{proposition}[theorem]{Proposition}
\theoremstyle{definition}\newtheorem{definition}[theorem]{Definition}
\newtheorem{remark}[theorem]{Remark}
\newtheorem{example}{Example}[section]
\newcommand{\M}{\mathcal M}
\newcommand{\D}{\mathcal D}
\title{Mixing Functions and Curvatures of Sprays}
\author{Zhongmin Shen}

\begin{document}
\begin{abstract}
Every reversible spray on a manifold determines a mixing function by means of its geodesics. In this paper, we express the Berwald curvature and the Riemann curvature of a spray in terms of its mixing function. We show that a simple identity for the midpoints of geodesics characterizes locally flat affine sprays. We also discuss some problems in color geometry.
\end{abstract}
\maketitle
\section{Introduction}

Let $G$ be a reversible spray on a manifold $N$. For any two points $p,q\in N$ sufficiently close to each other, let $\gamma=\gamma(t)$, $0\leq t\leq 1$, be the short geodesic of $G$ with $\gamma(0)=p$ and $\gamma(1)=q$. Put
\[
 \M(p,q,t):=\gamma(t).
\]
We call $\M$ the {\it mixing function} of $G$. In particular, $m(p,q):=\M(p,q,1/2)$ is the midpoint of the geodesic from $p$ to $q$.

For the standard Euclidean metric on $\mathbb R^n$, we have
\[
 \M(p,q,t)=(1-t)p+tq.
\]
For three points $p,q,r\in\mathbb R^n$, we may first take the midpoint of $p$ and $q$ and then go one third of the way from this midpoint to $r$. We obtain the point $(p+q+r)/3$.

We may also take the midpoint of $q$ and $r$ and then go two thirds of the way from $p$ to this midpoint. We obtain the same point. Namely, if we put
\begin{equation}\label{main}
 P:=\M(m(p,q),r,1/3),\qquad Q:=\M(p,m(q,r),2/3),
\end{equation}
then $P=Q$.

For an arbitrary reversible spray $G$ on a manifold $N$, we still have $P=Q$ if $r=p$. In fact, both points are equal to $\M(p,q,1/3)$. However, if we move $r$ away from $p$, the two points may be different. It is interesting to know how this difference is related to the curvatures of $G$.

In information geometry, a divergence function of two points gives rise to a Riemannian metric and a pair of dual connections by differentiation along the diagonal \cite{Nielsen}. In our case, $\M(p,q,t)$ is a point of $N$. Thus we may apply $\M$ twice as in \eqref{main} and compare the two points so obtained.

Let $x\in N$ and $u,v\in T_xN$. Put
\[
 p=x,\qquad q=\exp_x(\varepsilon u),\qquad r=\exp_x(\varepsilon v),
\]
where $\exp_x$ denotes the exponential map of $G$ at $x$. Denote its local inverse by $\log_x$. Put
\[
 \Delta_x(\varepsilon;u,v):=\log_x P-\log_x Q.
\]
We call $\Delta_x$ the {\it mixing defect} at $x$. For $u\ne0$ and $v$ sufficiently close to $0$, we have
\[
 \Delta_x(\varepsilon;u,v)=\varepsilon^2\D_2(x;u,v)
 +\varepsilon^3\D_3(x;u,v)+O(\varepsilon^4),
 \qquad \varepsilon\downarrow0.
\]
Here $\D_2$ is smooth in $v$ and $\D_3$ is $C^1$ in $v$ near $v=0$ (Theorem~\ref{berwaldrecover} and Lemma~\ref{uniformcubic}).

We have the following theorem.

\begin{theorem}\label{mainthm}
Let $G$ be a reversible spray on a manifold $N$. For any $0\ne u\in T_xN$ and $w\in T_xN$, the Berwald curvature $B_u$ and the Riemann curvature $R_u$ of $G$ are given by

\begin{align}
 B_u(w,w,w)&=-3\left.\frac{d^3}{ds^3}\D_2(x;u,sw)\right|_{s=0},\label{mainB}\\
 R_u(w)&=-27\left.\frac{d}{ds}\D_3(x;u,sw)\right|_{s=0}.\label{mainR}
\end{align}
\end{theorem}

Note that in both formulas we take $v=sw$ and differentiate at $s=0$, i.e., $r=p$. In \eqref{mainB} we differentiate the coefficient of $\varepsilon^2$ three times. In \eqref{mainR} we differentiate the coefficient of $\varepsilon^3$ only once. In particular, we do not assume that $G$ is affine in \eqref{mainR}.

A spray is said to be {\it locally flat affine} if around each point there is a local coordinate system in which its geodesic equations are $\ddot x^i=0$. We obtain the following corollary.

\begin{corollary}\label{maincor}
Let $G$ be a reversible spray on a manifold $N$. Then $G$ is locally flat affine if and only if $P=Q$ in \eqref{main} for any three sufficiently close points $p,q,r\in N$. The same conclusion holds if we replace $P=Q$ by

\begin{equation}\label{midid}
 m(m(p,q),m(p,r))=m(p,m(q,r)).
\end{equation}
\end{corollary}

The two curvatures in Theorem~\ref{mainthm} play different roles. The condition $B=0$ implies that $G$ is affine. In this case $R=0$ implies that the affine connection is flat. There are reversible Finsler metrics with $R=0$ and $B\ne0$ (Example~\ref{ratlaw}).

One of our motivations comes from color geometry. Suppose that for any two nearby colors $p$ and $q$ we are given a color $m(p,q)$ which appears to be halfway between $p$ and $q$. Can we find local coordinates in which $m(p,q)=(p+q)/2$? If these midpoints are induced by a reversible spray, Corollary~\ref{maincor} gives an answer to this question.

\section{Mixing functions and sprays}
We first recall a few facts about sprays \cite{Shen,BaoChernShen}. Put $TN^\circ=\{(x,y)\in TN:y\ne0\}$, the slit tangent bundle. A dot denotes differentiation with respect to the curve parameter.
Let $(x^i,y^i)$ be the standard coordinates on $TN$, where $y=y^i\partial/\partial x^i\in T_xN$. We sum over repeated upper and lower indices from $1$ to $n=\dim N$. A spray is given by
\[
 G=y^i\frac{\partial}{\partial x^i}-2G^i(x,y)\frac{\partial}{\partial y^i},
\]
where $G^i$ are smooth on $TN^\circ$ and $G^i(x,\lambda y)=\lambda^2G^i(x,y)$ for $\lambda>0$. We also write $G(x,y)$ for the array of coefficients in a fixed chart. The spray is reversible if $G(x,-y)=G(x,y)$. It is affine if $G^i(x,y)=\Gamma^i_{jk}(x)y^jy^k/2$ for a torsion-free connection, and locally flat affine if these coefficients vanish in suitable coordinates around each point. Its geodesics satisfy
\[
 \ddot x^i+2G^i(x,\dot x)=0,
\]
where $\dot x$ denotes the velocity. We put $G^i(x,0)=0$. On compact coordinate neighborhoods, homogeneity gives
\[
 G^i=O(|y|^2),\qquad G^i_{x^j}=O(|y|^2),\qquad G^i_{y^j}=O(|y|).
\]
Indeed, it suffices to bound these functions on $|y|=1$, where $|\cdot|$ denotes the Euclidean norm in the coordinates. Subscripts $x^j,y^j$ denote partial derivatives. Thus the extension is $C^1$ on $TN$. We do not assume that it is $C^2$ at $y=0$.

The algebraic study of weighted combinations goes back to Stone \cite{Stone}. Klapka \cite{Klapka} used the subsegment identity below to characterize geodesics of linear connections in the smooth case. He also gave examples involving nonlinear homogeneous connections. Kock \cite{Kock} studied infinitesimal midpoints and torsion-free affine connections. Kim and Lawson \cite{KimLawson} compared geodesic, symmetry and metric midpoints and studied maps preserving local midpoints. Our question is how to recover the two curvatures from the failure of two groupings to agree. We allow the spray coefficients to be smooth only off the zero section. For related constructions see the work on geodesic loops \cite{Kikkawa,Sabinina}, means on manifolds \cite{Pennec} and consistent geodesic bicombings \cite{DescombesLang}.

We shall first characterize the mixing functions of reversible sprays. All the following considerations are local.
\begin{definition}\label{defmix}
Let $U$ be a symmetric open neighborhood of the diagonal in $N\times N$. A continuous map $\M:U\times[0,1]\to N$ is called a {\it regular symmetric mixing function} if it satisfies the following conditions.
\begin{enumerate}
\item For $(p,q)\in U$ and $s,t,r\in[0,1]$,
\begin{align}
 \M(p,q,0)&=p,\qquad \M(p,q,1)=q,\label{ends}\\
 \M(\M(p,q,s),\M(p,q,t),r)&=\M(p,q,(1-r)s+rt).\label{cons}
\end{align}
Here and below the identities are local. We take $p,q$ sufficiently close that all the indicated pairs belong to $U$.
\item For $p\ne q$ the map $\M$ is jointly smooth in the endpoints and the parameter, with smoothness up to $t=0,1$ understood in the one-sided sense. Put
\[
 V_p(q)=V(p,q):=\partial_t\M(p,q,0),\qquad V_p(p)=0.
\]
After restriction to a neighborhood of the diagonal, $(p,q)\mapsto(p,V_p(q))$ is a homeomorphism onto a neighborhood of the zero section in $TN$ and a smooth diffeomorphism off the diagonal.
\end{enumerate}
\end{definition}
Note that all the points in \eqref{cons} lie on the same curve. For instance, putting $\gamma(t)=\M(p,q,t)$, we have
\[
 m(\gamma(1/4),\gamma(3/4))=\gamma(1/2).
\]
In \eqref{main} we do not require that $r$ lie on the curve from $p$ to $q$.

Taking $s=t=0$ and then $(s,t)=(1,0)$ in \eqref{cons}, we obtain
\[
 \M(p,p,r)=p,\qquad \M(q,p,r)=\M(p,q,1-r).
\]
Thus symmetry follows from allowing both orders of $s$ and $t$.

For a fixed $p\in N$, let $E_p$ denote the inverse of $V_p$. Thus $q=E_p(v)$ if and only if the curve $\gamma(t)=\M(p,q,t)$ has initial velocity $v$.

\begin{theorem}\label{correspondence}
Let $\M$ be a regular symmetric mixing function on a manifold $N$. Then there is a unique reversible spray $G$ on $N$ whose local mixing function is $\M$. Conversely, every reversible spray induces such a mixing function.
\end{theorem}
\begin{proof}
Fix $p\in N$. By Definition~\ref{defmix}, $E_p$ is defined on a small ball about $0$ in $T_pN$. For a nonzero vector $v$ in this ball, put
\[
 \gamma_v(t):=\M(p,E_p(v),t).
\]
Then $\gamma_v(0)=p$ and $\dot\gamma_v(0)=v$.

By \eqref{cons}, $\M(p,\gamma_v(s),t)=\gamma_v(st)$. Differentiating with respect to $t$ at $t=0$, we obtain $V_p(\gamma_v(s))=sv$. Thus
\[
 E_p(sv)=\gamma_v(s),\qquad \gamma_{sv}(t)=\gamma_v(st),\quad 0<s\leq1.
\]
In a local coordinate system put
\begin{equation}\label{recover}
 G^i(p,v)=-\tfrac12\ddot\gamma_v^i(0).
\end{equation}
Differentiating $\gamma_{sv}(t)=\gamma_v(st)$ twice in $t$ at zero gives $G(p,sv)=s^2G(p,v)$. We can now define the coefficients on the whole slit tangent bundle. For any nonzero $v$ choose $a>0$ small and set $G(p,v)=a^{-2}G(p,av)$. The scaling identity makes the choice immaterial. Smoothness follows from the smooth inverse of the joint map $(p,q)\mapsto(p,V(p,q))$ off the diagonal, using a fixed small $a$ locally.

Under a change of coordinates $\widetilde x^a=\widetilde x^a(x)$, the chain rule gives
\[
 \widetilde G^a=\frac{\partial\widetilde x^a}{\partial x^i}G^i
 -\frac12\frac{\partial^2\widetilde x^a}{\partial x^i\partial x^j}v^iv^j.
\]
Thus $G=y^i\partial_{x^i}-2G^i\partial_{y^i}$ is a spray on $N$.

We claim that every curve $\gamma(t)=\M(p,q,t)$ is a geodesic of $G$. This is clear if $p=q$.

For $\gamma(t)=\M(p,q,t)$ with distinct endpoints, $V_p(\gamma(t))=tV_p(q)$ proves injectivity. For $s<1$ and small $h>0$, consistency gives
\[
 \M(\gamma(s),\gamma(s+h),t)=\gamma(s+ht).
\]
The initial velocity on the left is $V_{\gamma(s)}(\gamma(s+h))$. It is nonzero since $\gamma(s+h)\ne\gamma(s)$. Differentiating the right side at $t=0$ gives $h\dot\gamma(s)$. Taking the second derivative and using \eqref{recover}, we obtain
\[
 h^2\ddot\gamma^i(s)=-2G^i(\gamma(s),h\dot\gamma(s))
                    =-2h^2G^i(\gamma(s),\dot\gamma(s)).
\]
Dividing by $h^2$ gives the geodesic equation at $s$.

By symmetry $t\mapsto\gamma(1-t)$ is the mixing curve from $q$ to $p$. Applying the same argument to it shows that $\dot\gamma(1)\ne0$ and that
\[
 G^i(\gamma(s),-\dot\gamma(s))=G^i(\gamma(s),\dot\gamma(s)),\qquad 0<s<1.
\]
Letting $s\to0$ gives reversibility for each small initial velocity $v$. Homogeneity extends it to every $v$. Formula~\eqref{recover} also proves uniqueness.

Conversely, let a reversible spray be given. At the zero section the coefficients and their first derivatives vanish. Thus the spray has a $C^1$ geodesic vector field across the zero section. Its flow defines $\exp_p(v)$, the endpoint at time one. The derivative in $v$ at zero is the identity, as follows from the linearized equation $\ddot x=0$ at the constant solution. The $C^1$ inverse function theorem for $(p,v)\mapsto(p,\exp_p(v))$ gives a joint local inverse, smooth away from zero by smooth dependence and invertibility of the derivative. After shrinking neighborhoods define
\[
 \M(p,q,t)=\exp_p(t\exp_p^{-1}(q)).
\]
Let $\gamma(t)=\M(p,q,t)$. For $s,t\in[0,1]$ the curve $r\mapsto\gamma(s+r(t-s))$ has velocity $(t-s)\dot\gamma$ and acceleration $(t-s)^2\ddot\gamma$ at the corresponding parameter. By homogeneity and reversibility it satisfies the geodesic equation also when $t<s$. For $t=s$ it is constant. Uniqueness of the short geodesic joining its endpoints gives \eqref{cons}. The initial velocity is $\exp_p^{-1}(q)$, so the required regularity follows. In particular, $E_p=\exp_p$. This completes the proof.
\end{proof}
\begin{remark}
If $G$ is twice differentiable in the fiber at zero, expand $G(x,ty)$ at $t=0$, divide by $t^2$ and let $t\downarrow0$. By homogeneity we obtain $G^i(x,y)=\frac12\Gamma^i_{jk}(x)y^jy^k$. Here $\Gamma^i_{jk}(x)=G^i_{y^jy^k}(x,0)$. Thus imposing smoothness across the diagonal on the mixing function, together with smooth invertibility of its initial velocity map there, restricts the theory to affine sprays. This is why the off-diagonal regularity is essential.
\end{remark}

\section{The second-order mixing defect}
In this section, we shall express the Berwald curvature of a reversible spray $G$ in terms of its mixing function $\M$. Let $P,Q$ be given by \eqref{main}. Then $P$ lies on the geodesic from $m(p,q)$ to $r$ and $Q$ lies on the geodesic from $p$ to $m(q,r)$.

In a local coordinate system we denote by $x+\varepsilon u$ the point with coordinates $x^i+\varepsilon u^i$. We first prove the following lemma. Here $u,v\in T_xN$ and $\varepsilon\downarrow0$.
\begin{lemma}\label{expansion}
\begin{equation}\label{second}
\M(x+\varepsilon u,x+\varepsilon v,t)=x+\varepsilon((1-t)u+tv)+\varepsilon^2t(1-t)G(x,v-u)+O(\varepsilon^3).
\end{equation}
The remainder is uniform in $t\in[0,1]$ for fixed $u,v$.
\end{lemma}
\begin{proof}
Write the geodesic as $x+\varepsilon z(t)$. By homogeneity the boundary value problem becomes
\[
 z''=-2\varepsilon G(x+\varepsilon z,z'),\qquad z(0)=u,\quad z(1)=v.
\]
At $\varepsilon=0$ the solution is $z_0(t)=u+t(v-u)$. If we prescribe the initial velocity $a$ instead of the final point, the endpoint at $\varepsilon=0$ is $u+a$. Its derivative with respect to $a$ is the identity. Hence the implicit function theorem determines the initial velocity for small $\varepsilon$.

If $u\ne v$, then $z_0'$ never vanishes and the solution depends smoothly on $\varepsilon$. Differentiating at zero, we find that $w=\partial_\varepsilon z|_0$ satisfies
\[
 w''=-2G(x,v-u),\qquad w(0)=w(1)=0.
\]
Thus $w=t(1-t)G(x,v-u)$. Substituting $z=z_0+\varepsilon w+O(\varepsilon^2)$ gives \eqref{second}. If $u=v$, the solution is constant.

We shall also use the formula when the scaled endpoints vary with $\varepsilon$. On a compact set of endpoint pairs, the same implicit function argument with the $C^1$ extension of $G$ gives $z-z_0=O(\varepsilon)$ in $C^1$ uniformly. Consequently $z''=-2\varepsilon G(x,v-u)+O(\varepsilon^2)$. Integrating twice with the prescribed endpoints proves the required estimate even if the two scaled endpoints approach each other.
\end{proof}
Note that $\M$ is determined by $m$. In fact, by taking successive midpoints we obtain $\M(p,q,j/2^k)$ for $0\leq j\leq 2^k$. By continuity we obtain $\M(p,q,t)$ for all $t\in[0,1]$. Moreover, putting $u=0$, $v=y$ and $t=1/2$ in \eqref{second}, we obtain
\begin{equation}
G(x,y)=4\lim_{\varepsilon\downarrow0}\frac{m(x,x+\varepsilon y)-x-\varepsilon y/2}{\varepsilon^2}.
\end{equation}
For $p=x$, $q=x+\varepsilon u$, $r=x+\varepsilon v$, set
\[
P=\M(m(p,q),r,1/3),\qquad Q=\M(p,m(q,r),2/3).
\]
The first-order terms agree. Define $\D_2(x;u,v)=\lim_{\varepsilon\downarrow0}(P-Q)/\varepsilon^2$. For instance, in computing $P$ the first midpoint is
\[
 m(p,q)=x+\tfrac{\varepsilon}{2}u+\tfrac{\varepsilon^2}{4}G(x,u)+O(\varepsilon^3).
\]
Its quadratic term enters the second mixture with weight $2/3$, giving $G(x,u)/6$. The second step contributes another term with direction $v-u/2$ and factor $(1/3)(2/3)$. Carrying out the same calculation for $Q$ gives
\begin{align*}
P&=x+\tfrac\varepsilon3(u+v)+\varepsilon^2\{\tfrac16G(x,u)+\tfrac29G(x,v-u/2)\}+O(\varepsilon^3),\\
Q&=x+\tfrac\varepsilon3(u+v)+\varepsilon^2\{\tfrac16G(x,v-u)+\tfrac1{18}G(x,u+v)\}+O(\varepsilon^3).
\end{align*}
Thus
\begin{equation}\label{D2}
18\D_2=3G(x,u)+G(x,2v-u)-3G(x,v-u)-G(x,u+v).
\end{equation}
We claim that $\D_2(x;u,v)$ is independent of the choice of local coordinates. For the same three points, the scaled coordinate displacements in a new chart $\Phi$ are $d\Phi_x u+O(\varepsilon)$ and $d\Phi_x v+O(\varepsilon)$. By the uniform estimate in Lemma~\ref{expansion} and continuity of the right side of \eqref{D2}, these errors do not affect the limiting coefficient. As for the outputs, $P-x$ and $Q-x$ are $O(\varepsilon)$ and $P-Q=O(\varepsilon^2)$. Taylor's formula gives
\[
 \Phi(P)-\Phi(Q)=d\Phi_x(P-Q)+O(\varepsilon^3).
\]
After division by $\varepsilon^2$ the error tends to zero. Equivalently, the inhomogeneous quadratic part in the transformation law of $G$ cancels in \eqref{D2}. Consequently $\D_2$ is a tangent vector depending intrinsically on $x,u,v$.

This is also the coefficient in the introduction. Indeed, replacing the coordinate inputs by the exponential inputs changes the scaled displacements by $O(\varepsilon)$, which does not change the limit just computed. Moreover, in coordinates
\[
 \log_x P-\log_x Q=\int_0^1 d(\log_x)_{Q+t(P-Q)}(P-Q)\,dt.
\]
The differential tends uniformly to $I$ by the $C^1$ inverse function theorem in Section~2. Hence applying $\log_x$ does not change the quadratic coefficient. This argument works for every $v$.

At a fixed $x$ we write $G(w)=G(x,w)$. For $u\ne0$, $D^kG_u$ denotes the $k$th derivative of the map $w\mapsto G(w)$ at $u$. In particular $D^2G_u(w,w)$ is the second derivative of $G(u+tw)$ at $t=0$.
\begin{theorem}\label{affine}
The second-order defect vanishes identically if and only if the spray is affine.
\end{theorem}
\begin{proof}
Quadratic forms satisfy \eqref{D2} with zero right-hand side. Conversely, fix $x$ and omit it from the notation. Substituting $v=u+w$ in \eqref{D2} gives
\[
3G(u)+G(u+2w)=3G(w)+G(2u+w).
\]
Fix $u\ne0$ and replace $w$ by $tw$ for $t>0$. By homogeneity the right side becomes $3t^2G(w)+4G(u+tw/2)$. Taylor expansion at $u$ and comparison of the quadratic coefficients give
\[
2D^2G_u(w,w)=3G(w)+\tfrac12D^2G_u(w,w).
\]
Hence $G(w)=\frac12D^2G_u(w,w)$ for every $w$. This is a quadratic form. The coefficients depend smoothly on $x$, as can be seen by choosing a local nonzero vector field $u$.
\end{proof}
For a spray $G$, put
\[
 N^i_j=G^i_{y^j},\qquad \Gamma^i_{jk}=G^i_{y^jy^k},\qquad
 B^i{}_{jkl}=\frac{\partial\Gamma^i_{jk}}{\partial y^l}.
\]
These are the coefficients of the nonlinear connection, the Berwald connection and the Berwald curvature, respectively. In particular
$B_u(a,b,c)^i=B^i{}_{jkl}(x,u)a^jb^kc^l$.
If $B=0$, the $\Gamma^i_{jk}$ are constant on each connected component of a slit tangent space. For $n\ge2$ this space is connected. For $n=1$ the two constants agree by reversibility. Euler's identity for homogeneous functions gives $2G^i=\Gamma^i_{jk}y^jy^k$. Thus $B=0$ if and only if $G$ is affine.

\begin{theorem}\label{berwaldrecover}
For $u\ne0$, the map $v\mapsto\D_2(x;u,v)$ is smooth near zero. Its value and its first two derivatives there vanish, and
\begin{equation}\label{mixedB}
 B_u(a,b,c)=-3D_v^3\D_2(x;u,0)[a,b,c].
\end{equation}
Here $D_v^3$ denotes the third differential in the variable $v$.
\end{theorem}
\begin{proof}
Fix $x$ and write $G(y)=G(x,y)$. By reversibility, \eqref{D2} becomes
\[
 18\D_2(x;u,v)=3G(u)+G(u-2v)-3G(u-v)-G(u+v).
\]
All arguments on the right stay away from zero for $|v|<|u|/2$.
The constant terms cancel. For $j=1,2,3$, differentiation at $v=0$ gives
\[
 18 D_v^j\D_2(x;u,0)=\{(-2)^j-3(-1)^j-1\}D^jG_u.
\]
The factors are $0,0,-6$, respectively. Since $D^3G_u=B_u$, this proves \eqref{mixedB}. Taking $a=b=c=w$ gives \eqref{mainB}.
\end{proof}

\begin{remark}
One can also start the third point at $q$. In fact,
\begin{equation}\label{recoverB}
 B_u(w,w,w)=\frac{12}{5}\left.\frac{d^3}{ds^3}\D_2(x;u,u+sw)\right|_{s=0}.
\end{equation}
By homogeneity and reversibility, for either sign of $s$,
\[
18\D_2(x;u,u+sw)=3G(u)+G(u+2sw)-3s^2G(w)-4G(u+sw/2).
\]
The third derivative of the right side at zero is $(8-4/8)B_u(w,w,w)$. This proves \eqref{recoverB}. At $v=u$ this computation uses only derivatives along a line. At $v=0$ we have the full third differential in \eqref{mixedB}.
\end{remark}

\section{The third-order defect of affine sprays}\label{seca}
By Theorem~\ref{affine}, $\D_2=0$ if and only if $G$ is affine. In this case we can express $\D_3$ in terms of the curvature tensor of the corresponding affine connection.

Let $\nabla$ be the torsion-free connection of the affine spray. For vector fields $X,Y,Z$ we use the convention
\[
 R(X,Y)Z=\nabla_X\nabla_Y Z-\nabla_Y\nabla_X Z-\nabla_{[X,Y]}Z,
\]
where $[X,Y]$ denotes the Lie bracket. Fix $o\in N$ and take normal coordinates $z$ centered at $o$, so $z(\exp_o v)=v$ in a chosen basis of $T_oN$. The connection coefficients vanish at $o$. Put
\[
 A^i_{jkl}=\frac{\partial\Gamma^i_{jk}}{\partial z^l}(0),\qquad
 A(a,b,c)^i=A^i_{jkl}a^jb^kc^l.
\]
Then $\Gamma^i_{jk}(z)=A^i_{jkl}z^l+O(|z|^2)$ and $A(a,b,c)=A(b,a,c)$. In these coordinates every radial line $t\mapsto td$ is a geodesic. Its equation gives $A(d,d,d)=0$. Replacing $d$ by $d+sz$ and equating the coefficient of $s$ to zero, we obtain
\[
A(d,d,z)+2A(z,d,d)=0.
\]
At the origin, $R(z,d)d=A(d,d,z)-A(z,d,d)$, so $A(d,d,z)=\frac23R(z,d)d$.
\begin{lemma}\label{third}
In affine normal coordinates,
\begin{equation}\label{thirdformula}
\M(\varepsilon u,\varepsilon v,t)=\varepsilon((1-t)u+tv)+\tfrac{\varepsilon^3}{3}t(1-t)R(u,v)(v-u)+O(\varepsilon^4).
\end{equation}
\end{lemma}
\begin{proof}
Put $d=v-u$. By Lemma~\ref{expansion} and $G(o,d)=0$ the quadratic term vanishes. The coefficients of an affine spray are smooth also at zero. Hence the boundary value argument in that lemma gives, in the $C^2$ norm,
\[
 z(t)=\varepsilon(u+td)+\varepsilon^3w(t)+O(\varepsilon^4).
\]
In the geodesic equation $\ddot z^i+\Gamma^i_{jk}(z)\dot z^j\dot z^k=0$, the cubic term of the second summand is $A(d,d,u+td)^i$. Since $A(d,d,d)=0$, we obtain
\[
 w''=-A(d,d,u),\qquad w(0)=w(1)=0.
\]
Thus $w=t(1-t)A(d,d,u)/2$. Now $A(d,d,u)=2R(u,d)d/3$ and $R(u,d)=R(u,v)$. Substituting gives \eqref{thirdformula}.
\end{proof}
Now take $p=o$, $q=\varepsilon u$ and $r=\varepsilon v$. Since the radial geodesics are straight lines in these coordinates, we have
\[
 m(o,q)=\varepsilon u/2,\qquad \M(o,m(q,r),2/3)=2m(q,r)/3.
\] To compute $P$ apply Lemma~\ref{third} to $u/2,v$ at $t=1/3$. To compute $Q$ apply it to $u,v$ at $t=1/2$ and multiply by $2/3$. Hence
\begin{align*}
P&=\tfrac\varepsilon3(u+v)+\tfrac{\varepsilon^3}{27}R(u,v)(v-u/2)+O(\varepsilon^4),\\
Q&=\tfrac\varepsilon3(u+v)+\tfrac{\varepsilon^3}{18}R(u,v)(v-u)+O(\varepsilon^4).
\end{align*}
\begin{theorem}\label{curvature}
The third-order defect $\D_3(u,v)=\lim_{\varepsilon\downarrow0}(P-Q)/\varepsilon^3$ in affine normal coordinates is
\begin{equation}\label{D3}
\D_3(u,v)=\tfrac1{54}R(u,v)(2u-v).
\end{equation}
It determines the entire curvature tensor. In particular, it vanishes identically if and only if the connection is flat.
\end{theorem}
\begin{proof}
Subtracting the preceding expansions gives $R(u,v)\{2(v-u/2)-3(v-u)\}/54$ as the cubic coefficient, which is \eqref{D3}. The right side is independent of the chosen basis of $T_oN$. Interchanging $u,v$ gives
\begin{align*}
R(u,v)u&=18(2\D_3(u,v)-\D_3(v,u)),\\
R(u,v)v&=18(\D_3(u,v)-2\D_3(v,u)).
\end{align*}
Thus we know $R(u,v)v$ for all $u,v$. To determine $R(u,v)w$, we shall use the first Bianchi identity.

Consider the difference $T$ of two curvature tensors having the same values $R(u,v)v$. Polarization gives $T(u,v)w+T(u,w)v=0$. Together with skew symmetry in the first two slots this makes $T(u,v)w$ alternating in all three arguments. The first Bianchi identity gives
\[
 0=T(u,v)w+T(v,w)u+T(w,u)v=3T(u,v)w.
\]
Hence $T=0$.
\end{proof}
\section{The midpoint identity}
In \eqref{main} we divide certain geodesics into two or three equal parts. In this section, we shall use only midpoints. For the standard Euclidean metric, both sides of \eqref{midid} are equal to $(2p+q+r)/4$. We shall compute their difference for an arbitrary reversible spray.

Fix $x$ and put $p=x$, $q=x+\varepsilon u$, $r=x+\varepsilon v$ in a coordinate system. Let
\[
 A_\varepsilon=m(m(p,q),m(p,r)),\qquad
 B_\varepsilon=m(p,m(q,r)).
\]
Write $G(w)=G(x,w)$. Both points have linear term $\varepsilon(u+v)/4$.

\begin{theorem}\label{midrig}
The quadratic coefficient $\E_2$ of $A_\varepsilon-B_\varepsilon$ is given by
\begin{equation}\label{paral}
16\E_2(u,v)=2G(u)+2G(v)-G(u+v)-G(u-v).
\end{equation}
It vanishes identically if and only if the spray is affine. In this case the cubic coefficient is
\begin{equation}\label{midcubic}
\E_3(u,v)=\frac1{32}R(u,v)(u-v).
\end{equation}
It determines the curvature tensor of the connection.
\end{theorem}
\begin{proof}
By Lemma~\ref{expansion} the quadratic coefficients of $A_\varepsilon$ and $B_\varepsilon$ are, respectively,
\[
 \frac{G(u)+G(v)}8+\frac{G(v-u)}{16},\qquad
 \frac{G(v-u)}8+\frac{G(u+v)}{16}.
\]
Subtraction and reversibility give \eqref{paral}. As in \eqref{D2}, the quadratic term in the transformation law of $G$ cancels. If $\E_2=0$, replace $v$ by $tv$ in \eqref{paral}. Taking the second derivative at $t=0$ for $u\ne0$ gives
$2G(v)=D^2G_u(v,v)$. Conversely every quadratic form satisfies the parallelogram identity.

Suppose now that the spray is affine. Take normal coordinates at $x$. Radial midpoints are obtained by division by two. Thus $A_\varepsilon=m(\varepsilon u/2,\varepsilon v/2)$ and $B_\varepsilon=m(\varepsilon u,\varepsilon v)/2$. By Lemma~\ref{third},
\[
 A_\varepsilon-B_\varepsilon
 =\left(\frac18-\frac12\right)\frac{\varepsilon^3}{12}
 R(u,v)(v-u)+O(\varepsilon^4).
\]
This proves \eqref{midcubic}. Since the lower order differences vanish for all $u,v$, the leading cubic difference transforms as a tangent vector. Finally,
\[
 32\E_3(u,tv)=tR(u,v)u-t^2R(u,v)v.
\]
The coefficient of $t^2$ determines $R(u,v)v$. The polarization argument in Theorem~\ref{curvature} completes the proof.
\end{proof}

\begin{remark}
The midpoint defect also recovers the Berwald tensor directly. In \eqref{paral} replace $v$ by $u+tw$. The term $G(-tw)=t^2G(w)$ has zero third derivative. Since $D^3G_{2u}=D^3G_u/2$, we get
\[
 B_u(w,w,w)=\frac{32}{3}\left.\frac{d^3}{dt^3}\E_2(u,u+tw)\right|_{t=0}.
\]
\end{remark}

We shall use Theorem~\ref{midrig} in the proof of Corollary~\ref{rigidity} below.

\section{Higher-order defects for general sprays}
For a non-affine spray, the coefficient of $\varepsilon^3$ in the coordinate difference $P-Q$ may depend on the choice of local coordinates. We first give the computation.

Let $u\ne v$ and put $d=v-u$. In the following formula, $G$, $G_x$ and $G_y$ are evaluated at $(x,d)$. By the geodesic equation we have
\begin{align}
\M(x+\varepsilon u,x+\varepsilon v,t)
={}&x+\varepsilon(u+td)+\varepsilon^2t(1-t)G\notag\\
&+\varepsilon^3 T_x(u,v,t)+O(\varepsilon^4),\notag\\
T_x(u,v,t)={}&t(1-t)G_x[u]+\tfrac{t-t^3}{3}G_x[d]\notag\\
&+\tfrac{t(1-t)(1-2t)}{3}G_y[G].\label{T}
\end{align}
Here $G_x[u]$ means the directional derivative in the base variable, and $G_y[G]$ means the derivative in the velocity variable applied to $G(x,d)$. To verify the formula write the geodesic as
\[
 x+\varepsilon(u+td)+\varepsilon^2t(1-t)G+\varepsilon^3 b(t)+O(\varepsilon^4).
\]
In the rescaled equation of Lemma~\ref{expansion}, the first change of position is $\varepsilon(u+td)$ and the first change of scaled velocity is $\varepsilon(1-2t)G$. Thus $b(t)$ has zero boundary values and satisfies
$b''=-2G_x[u+td]-2(1-2t)G_y[G]$. For constant vectors $U,V$, the solution of $b''=-2(U+tV)$ with $b(0)=b(1)=0$ is $b=t(1-t)U+(t-t^3)V/3$. Taking $U=G_x[u]+G_y[G]$ and $V=G_x[d]-2G_y[G]$ gives \eqref{T}. In particular, $T_x(u,v,1/2)=G_x[u+v]/8$. The symmetric midpoint therefore satisfies
\[
m(x-\varepsilon y,x+\varepsilon y)=x+\varepsilon^2G(x,y)+O(\varepsilon^4).
\]
For the nested mixtures of Section 3, put $a=v-u/2$ and $b=(u+v)/2$. These are the leading directions of the two outer mixtures. In the first mixture the initial endpoint is displaced by $\varepsilon^2G(x,u)/4$ to second order. In the second the final endpoint is displaced by $\varepsilon^2G(x,v-u)/4$. Thus the two scaled directions become
\[
 a-\tfrac{\varepsilon}{4}G(x,u)+O(\varepsilon^2),\qquad
 b+\tfrac{\varepsilon}{4}G(x,v-u)+O(\varepsilon^2).
\]
When $u,v-u,a,b$ are nonzero we can differentiate $G$ at each of these limiting directions. Expanding the outer mixtures by \eqref{T}, we obtain the following coefficient of $\varepsilon^3$ in $P-Q$
\begin{align*}
D_3^{\rm coord}={}&\tfrac23 T_x(0,u,1/2)-\tfrac23 T_x(u,v,1/2)\\
&+T_x(u/2,v,1/3)-T_x(0,b,2/3)\\
&-\tfrac1{18}G_y(x,a)[G(x,u)]-\tfrac1{18}G_y(x,b)[G(x,v-u)].
\end{align*}
Here $G_y(x,a)$ acts on the vector in brackets, and similarly for $b$. For example the change $-\varepsilon G(x,u)/4$ in the first direction is multiplied by $(1/3)(2/3)$, giving the factor $-1/18$. The last two terms come from differentiating the quadratic term with respect to the perturbed endpoints. Unlike the quadratic defect, this cubic coordinate coefficient need not transform as a vector.

For example, keep the input curves fixed and write $P=x+\varepsilon c+O(\varepsilon^2)$ and $P-Q=\varepsilon^2\D_2+\varepsilon^3 H+O(\varepsilon^4)$. In a new chart $\Phi$ the cubic coefficient of $\Phi(P)-\Phi(Q)$ is
\[
 d\Phi_x H+d^2\Phi_x(c,\D_2).
\]
The extra term explains why the argument of Section~4 works once $\D_2$ vanishes.

\subsection*{The intrinsic expansion}
We return to $p=x$, $q=\exp_x(\varepsilon u)$ and $r=\exp_x(\varepsilon v)$. For later use let $a,b,c>0$ with $a+b+c=1$. They are the weights of $p,q,r$, respectively. In the rest of this section these letters denote weights. Put
\[
 k=\frac{b}{a+b},\qquad l=\frac{b}{b+c},
\]
and define
\begin{align}
 P_{abc}&=\M(r,\M(p,q,k),a+b),\label{wgP}\\
 Q_{abc}&=\M(p,\M(r,q,l),b+c).\label{wgQ}
\end{align}
By the symmetry of $\M$, for $a=b=c=1/3$ these are just the two points in \eqref{main}. Put
\[
 \Delta^{abc}_x(\varepsilon;u,v)=\log_x P_{abc}-\log_x Q_{abc}.
\]
For equal weights we omit the superscript. At $v=0$ both points equal $\exp_x(\varepsilon b u)$ since $(a+b)k=(b+c)l=b$.

\begin{lemma}\label{uniformcubic}
Fix $x$, $u\ne0$ and the weights. On some closed ball $V$ about $0$ in $T_xN$ we have
\begin{equation}\label{wexp}
 \Delta_x^{abc}=\varepsilon^2\D_2^{abc}(x;u,v)
 +\varepsilon^3\D_3^{abc}(x;u,v)+O_{C^1(V)}(\varepsilon^4).
\end{equation}
Here the remainder and its first derivatives in $v$ are bounded by $C\varepsilon^4$ on $V$. The coefficients are intrinsic. In local coordinates, writing $G(y)=G(x,y)$, we have
\begin{align}
 \D_2^{abc}(x;u,v)
 &=\frac{ab}{a+b}G(u)+c(a+b)G(v-ku)\notag\\
 &\quad-\frac{bc}{b+c}G(v-u)-a(b+c)G(lu+(1-l)v).
 \label{wd2}
\end{align}
Formula~\eqref{wd2} gives the quadratic coefficient for all $v$.
\end{lemma}
\begin{proof}
Take coordinates with $x=0$ and identify $T_xN$ with the coordinate vector space. We first study the scaled geodesic with initial position $A$ and velocity $Y$. Its equation is
\begin{equation}\label{rescale8}
 Z''=-2\varepsilon G(\varepsilon Z,Z'),\qquad Z(0)=A,\quad Z'(0)=Y.
\end{equation}
For either sign of $\varepsilon\ne0$, $\varepsilon Z$ is the original geodesic by reversibility. At $\varepsilon=0$ we have $Z(t)=A+tY$. In a neighborhood of any fixed $Y\ne0$, smooth dependence on $(\varepsilon,A,Y)$ holds for $0\le t\le1$, since the limiting velocity never vanishes. At zero parameter the derivative of $Y\mapsto Z(1)$ is $I$. The implicit function theorem therefore gives a smooth extension of
\[
 S_\varepsilon(A,B,t)=\varepsilon^{-1}\M(\varepsilon A,\varepsilon B,t)
\]
near any limiting pair $A\ne B$. Its value at zero parameter is $(1-t)A+tB$. The same argument with $A=0$ shows that
\[
 E_\varepsilon(Y)=\varepsilon^{-1}\exp_x(\varepsilon Y),\qquad
 H_\varepsilon(Z)=\varepsilon^{-1}\log_x(\varepsilon Z)
\]
extend smoothly near nonzero directions. At $\varepsilon=0$ both maps are the identity.

We must consider $E_\varepsilon(v)$ at $v=0$ separately, since $\exp_x$ need not be twice differentiable at $0$. For $v\ne0$ write $v=\rho\theta$, where $\rho=|v|$ and $|\theta|=1$. Then
\[
 E_\varepsilon(v)=\rho E_{\varepsilon\rho}(\theta).
\]
For $j\ge1$, $\partial_\varepsilon^jE_\varepsilon(v)$ is $\rho^{j+1}$ times a smooth bounded function of $(\varepsilon\rho,\theta)$. Since $D_v\rho=\theta^T$ and $D_v\theta=(I-\theta\theta^T)/\rho$, we obtain
\[
 |\partial_\varepsilon^jE_\varepsilon(v)|\le C_j\rho^{j+1},
 \qquad \|D_v\partial_\varepsilon^jE_\varepsilon(v)\|\le C_j\rho^j.
\]
The constants are uniform by compactness of the sphere. For $j=0$ use $E_0(\theta)=\theta$ to write $E_\varepsilon(v)-v$ as $\varepsilon\rho^2$ times such a function. In particular $\|D_v E_\varepsilon(v)-I\|\le C|\varepsilon|\rho$. These estimates give continuous extensions of all the indicated derivatives at $v=0$, with $D_vE_\varepsilon(0)=I$. Thus $E_\varepsilon(v)$ is smooth in $\varepsilon$ with values in $C^1(V)$, although two derivatives in $v$ at zero need not exist.

The last step in $Q_{abc}$ starts at $x$. Thus $\log_x\M(x,z,t)=t\log_x z$ gives
\begin{align*}
 \varepsilon^{-1}\Delta_x^{abc}
 &= H_\varepsilon\big(S_\varepsilon(E_\varepsilon(v),E_\varepsilon(ku),a+b)\big)\\
 &\quad -(b+c)H_\varepsilon\big(S_\varepsilon(E_\varepsilon(v),E_\varepsilon(u),l)\big).
\end{align*}
At $(\varepsilon,v)=(0,0)$ the limiting endpoint pairs are $(0,ku)$ and $(0,u)$. In each pair the two endpoints are distinct. The corresponding arguments of $H_\varepsilon$ tend to $bu$ and $lu$, both nonzero. Thus, for $V$ sufficiently small, $S_\varepsilon$ and $H_\varepsilon$ in this expression are smooth in all their arguments.

The right hand side is smooth in $\varepsilon$ with values in $C^1(V)$ by the chain rule. At $\varepsilon=0$ the two terms cancel since both mixtures have scaled value $bu+cv$. Taylor expansion through degree two with integral remainder, followed by multiplication by $\varepsilon$, proves \eqref{wexp}. The coefficients are intrinsic by uniqueness of the expansion in $T_xN$.

For the quadratic term, the second order changes of the input points enter both groupings with the same weights and cancel. The two inner corrections in Lemma~\ref{expansion} have factors $(a+b)k(1-k)$ and $(b+c)l(1-l)$. The outer corrections have factors $c(a+b)$ and $a(b+c)$, with the directions shown in \eqref{wd2}. Subtraction gives that formula by reversibility. Applying $\log_x$ preserves this leading difference since $d(\log_x)_x=I$. This last calculation uses only the uniform second order expansion, so it applies also when the limiting endpoints coincide.
\end{proof}

\begin{remark}
For equal weights \eqref{wd2} reduces to \eqref{D2}. For an affine spray the normal coordinates of Section~\ref{seca} are precisely the coordinates given by $\log_x$. Thus the equal-weight cubic coefficient in \eqref{wexp} agrees with \eqref{D3} in that case. For a general spray we have used the inverse exponential only as a map into $T_xN$. We have made no assumption that it gives a smooth chart across the origin.
\end{remark}

\section{Riemann curvature and endpoint variations}\label{secjac}
We shall now prove \eqref{mainR}. Let $q(s)$ be a curve with $q(0)=q$ and $q'(0)=w$. For a fixed point $p\ne q$, the vector field
\[
 J(t)=\left.\frac{d}{ds}\M(p,q(s),t)\right|_{s=0}
\]
along $\gamma(t)=\M(p,q,t)$ is a Jacobi field with $J(0)=0$ and $J(1)=w$. We shall also need the Jacobi fields obtained by varying the first endpoint.

Let $\gamma(t)=\M(p,q,t)$ be a short nonconstant geodesic. Put $N(t)=(N^i_j(\gamma(t),\dot\gamma(t)))$, where $N^i_j=G^i_{y^j}$. For a vector field $J=J^i\partial/\partial x^i$ along $\gamma$ put
\[
 \left(\frac{DJ}{dt}\right)^i=\dot J^i+N^i_j(\gamma,\dot\gamma)J^j.
\]
A field is parallel if $DJ/dt=0$. For $a,b\in[0,1]$, let $\mathcal P_{a,b}:T_{\gamma(a)}N\to T_{\gamma(b)}N$ take the value of a parallel field at $a$ to its value at $b$. This map is linear since the reference velocity $\dot\gamma$ is fixed.

Put $G_x=(G^i_{x^j})$. The Riemann curvature of the spray along $\gamma$ is given in matrix form by
\[
 R_{\dot\gamma}=2G_x(\gamma,\dot\gamma)-\dot N-N^2.
\]
Here $\dot N$ is the derivative along $(\gamma,\dot\gamma)$. Since $\ddot\gamma^i=-2G^i$, this is the usual formula
\[
 R^i{}_k(x,y)=2G^i_{x^k}-y^jG^i_{x^jy^k}
 +2G^jG^i_{y^jy^k}-G^i_{y^j}G^j_{y^k}.
\]
It follows that $R_{\lambda y}=\lambda^2 R_y$ for $\lambda>0$. We call the spray $R$-flat if $R_y=0$ for all $y\ne0$.

In the following theorem $D_p\M$ and $D_q\M$ denote the differentials in the first and second endpoints, respectively, with $t$ fixed. Both take values in $T_{\gamma(t)}N$.
\begin{theorem}\label{jacmix}
For endpoint variations with velocities $u\in T_pN$ and $w\in T_qN$, the field $J=D_p\M[u]+D_q\M[w]$ is the unique solution of
\[
 D^2J/dt^2+R_{\dot\gamma}(J)=0,\qquad J(0)=u,\quad J(1)=w.
\]
The spray is R-flat if and only if $D_q\M(p,q,t)=t\mathcal P_{1,t}$ on every sufficiently short nonconstant mixing curve.
\end{theorem}
\begin{proof}
Differentiate the geodesic equation for a variation of both endpoints. This gives $\ddot J^i+2N^i_j\dot J^j+2G^i_{x^j}J^j=0$. In matrix notation the second covariant derivative is
\[
 \frac{D^2J}{dt^2}=\ddot J+2N\dot J+(\dot N+N^2)J.
\]
Comparing these formulas gives $D^2J/dt^2+R_{\dot\gamma}J=0$. The endpoint conditions follow by differentiating $\M(p,q,0)=p$ and $\M(p,q,1)=q$.

To prove uniqueness, let $H$ be the difference of two solutions. Put $v=\dot\gamma(0)$ and $a=DH/dt(0)$. Since $H(0)=0$, the field
\[
 \left.\frac{d}{ds}\exp_p(t(v+sa))\right|_{s=0}
\]
has the same initial data as $H$. Both solve the linearized geodesic equation. Hence they coincide. At $t=1$ we have $0=H(1)=d(\exp_p)_v(a)$. For a short geodesic this differential is invertible. Thus $a=0$ and $H=0$.

For $R=0$, parallel translation reduces the equation to $J''=0$, giving
\[
 J(t)=\mathcal P_{0,t}((1-t)u+t\mathcal P_{1,0}w).
\]
Conversely the asserted endpoint identity gives $D^2J/dt^2=0$ for $u=0$. For $0<t<1$ these fields span the tangent space as $w$ varies, so the Jacobi equation gives $R_{\dot\gamma(t)}=0$. Taking limits to the initial point and using homogeneity proves the assertion on the slit bundle.
\end{proof}
\begin{theorem}\label{jacexp}
Fix $y\ne0$ at $p$ and put $q_\varepsilon=\exp_p(\varepsilon y)$. With parallel translation along $\gamma_\varepsilon(t)=\exp_p(t\varepsilon y)$, set
\[
 L_\varepsilon(t)=\mathcal P_{t,0}D_q\M(p,q_\varepsilon,t)\mathcal P_{0,1}.
\]
Uniformly for $0\le t\le1$,
\[
 L_\varepsilon(t)=tI+\frac{\varepsilon^2}{6}(t-t^3)R_y+O(\varepsilon^3).
\]
In particular $R_y=16\lim_{\varepsilon\downarrow0}\varepsilon^{-2}(L_\varepsilon(1/2)-I/2)$.
\end{theorem}
\begin{proof}
Let $w\in T_pN$. Then $L_\varepsilon(t)w$ is the value at $t$ of the Jacobi field with initial value $0$ and final value $\mathcal P_{0,1}w$, translated back to $p$ along $\gamma_\varepsilon$.

Choose a parallel frame along $\gamma_\varepsilon$ by transporting a basis at $p$. In this frame $L=L_\varepsilon$ satisfies
\[
 L''+K_\varepsilon L=0,\qquad L(0)=0,\quad L(1)=I,
 \qquad K_\varepsilon=\mathcal P_{t,0}R_{\dot\gamma_\varepsilon(t)}\mathcal P_{0,t}.
\]
The curve $s\mapsto\exp_p(sy)$ has initial velocity $y$. Thus $\gamma_\varepsilon(t)=p+O(\varepsilon)$ and $\dot\gamma_\varepsilon(t)/\varepsilon=y+O(\varepsilon)$ in local coordinates. Since $N^i_j$ is homogeneous of degree one, the parallel frame differs from the initial frame by $O(\varepsilon)$. By the homogeneity of $R$,
\[
 K_\varepsilon(t)=\varepsilon^2R_y+O(\varepsilon^3)
\]
uniformly for $0\le t\le1$.

Put $U(t)=L(t)-tI$. Since $U(0)=U(1)=0$ and $-U''=K_\varepsilon L$, integration gives
\[
 U(t)=\int_0^1 k(t,s)K_\varepsilon(s)L(s)\,ds,\quad
 k(t,s)=\min(t,s)\{1-\max(t,s)\}.
\]
Indeed, splitting the integral at $s=t$ and differentiating twice gives the equation and both boundary values. The kernel is nonnegative and its integral in $s$ is $t(1-t)/2\le1/8$. Taking the supremum of the operator norm, we obtain
\[
 \|U\|_\infty\le\tfrac18\|K_\varepsilon\|_\infty(1+\|U\|_\infty).
\]
For sufficiently small $\varepsilon$ the coefficient on the right is less than $1/2$. Hence $U=O(\varepsilon^2)$. Substituting $L(s)=sI+O(\varepsilon^2)$ into the integral and using
$\int_0^1 k(t,s)s\,ds=(t-t^3)/6$ proves the expansion. At $t=1/2$ the coefficient is $1/16$, which gives the last assertion.
\end{proof}

\subsection*{The first variation of the defect}
We use a single parallel frame along $\gamma(t)=\exp_x(t\varepsilon u)$. For $0<h\le1$ fixed put $x_h=\gamma(h)$ and denote the two endpoint differentials of $\M(x,x_h,t)$ in this frame by $J_1(h,t)$ and $J_2(h,t)$. Their targets are at $\gamma(ht)$. Put $f(t)=(t-t^3)/6$. By Theorem~\ref{jacexp},
\begin{align}
 J_1(h,t)&=(1-t)I+\varepsilon^2 h^2 f(1-t)R_u+O(\varepsilon^3),\label{jone8}\\
 J_2(h,t)&=tI+\varepsilon^2 h^2 f(t)R_u+O(\varepsilon^3).\label{jtwo8}
\end{align}
Indeed, reparametrization multiplies the velocity by $h$ and the Jacobi coefficient by $h^2$. The frame remains parallel by homogeneity of $N^i_j$. For the first endpoint the boundary values are $I,0$, so the leading term under the integral in the preceding proof is $1-s$ in place of $s$. This gives $f(1-t)$.

\begin{proof}[Proof of \eqref{mainR}]
Set $v=sw$ and $r(s)=\exp_x(\varepsilon sw)$. Then $r(0)=x$ and $r'(0)=\varepsilon w$. Put $q=x_1$ and $c_0=x_{1/2}$. By symmetry,
\[
 P(s)=\M(r(s),c_0,2/3),\qquad
 Q(s)=\M(x,m(r(s),q),2/3).
\]
At $s=0$ both points equal $x_{1/3}$. In the parallel frame the chain rule gives
\[
 P'(0)-Q'(0)=\varepsilon(A-B)w,
\]
where
\[
 A=J_1(1/2,2/3),\qquad B=J_2(1/2,2/3)J_1(1,1/2).
\]
Both $P'(0)$ and $Q'(0)$ belong to $T_{x_{1/3}}N$. By \eqref{jone8} and \eqref{jtwo8}, we obtain
\begin{align*}
 A&=\tfrac13 I+\tfrac{\varepsilon^2}{81}R_u+O(\varepsilon^3),\\
 B&=\left(\tfrac23 I+\tfrac{5\varepsilon^2}{324}R_u\right)
    \left(\tfrac12 I+\tfrac{\varepsilon^2}{16}R_u\right)+O(\varepsilon^3)\\
  &=\tfrac13 I+\tfrac{4\varepsilon^2}{81}R_u+O(\varepsilon^3).
\end{align*}
The same differential $d(\log_x)_{x_{1/3}}$ acts on both velocities. In our frame its matrix tends to $I$ since $\log_x$ is $C^1$ at $x$. Hence
\begin{equation}\label{limit8}
 \left.\frac{d}{ds}\Delta_x(\varepsilon;u,sw)\right|_{s=0}
 =-\frac{\varepsilon^3}{27}R_u(w)+o(\varepsilon^3).
\end{equation}
By Lemma~\ref{uniformcubic} we may differentiate \eqref{wexp} at $s=0$ with an error $O(\varepsilon^4)$. Comparing the coefficients of $\varepsilon^2$ and $\varepsilon^3$ gives
\[
 \left.\frac{d}{ds}\D_2(x;u,sw)\right|_{s=0}=0,\qquad
 \left.\frac{d}{ds}\D_3(x;u,sw)\right|_{s=0}=-\frac1{27}R_u(w).
\]
This proves \eqref{mainR}. Together with Theorem~\ref{berwaldrecover}, this completes the proof of Theorem~\ref{mainthm}.
\end{proof}

\begin{remark}
Note that we differentiate the expansion in Lemma~\ref{uniformcubic} only once in $v$. The three derivatives in \eqref{mixedB} are taken directly in the explicit formula for $\D_2$. No third derivative of $\exp_x$ at zero is needed. For an affine spray, differentiating \eqref{D3} gives $R(u,w)u/27=-R_u(w)/27$, in agreement with \eqref{mainR}.
\end{remark}

\begin{corollary}\label{exact8}
A reversible spray is $R$-flat if and only if, for every sufficiently close pair $p\ne q$, we have
\begin{equation}\label{exacteq8}
 D_1\M(p,c_0,2/3)=D_2\M(p,c_0,2/3)D_1m(p,q),
 \qquad c_0=m(p,q).
\end{equation}
Here $D_i$ denotes the differential in the $i$th point. Both sides map $T_pN$ into $T_{\M(p,q,1/3)}N$.
\end{corollary}
\begin{proof}
For $R=0$ the Jacobi equation in the parallel frame is $J''=0$. Thus $J_1(h,t)=(1-t)I$ and $J_2(h,t)=tI$ exactly. Both sides of \eqref{exacteq8} have matrix $I/3$. Conversely the identity gives $A-B=0$ in the proof above. Dividing by $\varepsilon^2$ and passing to the limit gives $R_u=0$ for every $u\ne0$.
\end{proof}

Thus equality of the two mixtures for all triples implies local affine flatness, while agreement of their first variations at $r=p$ characterizes $R$-flatness alone. Example~\ref{ratlaw} distinguishes these two conditions.

\subsection*{Arbitrary positive weights}
For the weights in \eqref{wgP} and \eqref{wgQ}, put
\[
 C_{abc}=\frac{abc(1+b)}{3(a+b)(b+c)},\qquad
 H_{abc}=\frac{ac}{b}.
\]
Both constants are positive.

\begin{theorem}\label{weighted}
Let $G$ be a reversible spray. Fix any $a,b,c>0$ with $a+b+c=1$. For $u\ne0$ and $w\in T_xN$ we have
\begin{align}
 \left.\frac{d^3}{ds^3}\D_2^{abc}(x;u,sw)\right|_{s=0}
 &=-H_{abc}B_u(w,w,w),\label{generalB}\\
 \left.\frac{d}{ds}\D_3^{abc}(x;u,sw)\right|_{s=0}
 &=-C_{abc}R_u(w).\label{generalR}
\end{align}

\end{theorem}
\begin{proof}
By reversibility the three variable arguments of $G$ in \eqref{wd2} can be written as $ku-v$, $u-v$ and $lu+(1-l)v$. They are nonzero near $v=0$. Using $D^3G_{\lambda u}=\lambda^{-1}D^3G_u$ for $\lambda>0$, we obtain
\begin{align*}
 D_v^3\D_2^{abc}(x;u,0)
 &=\left\{-\frac{c(a+b)}k+\frac{bc}{b+c}
             -\frac{a(b+c)(1-l)^3}l\right\} B_u\\
 &=\frac{c}{b}\left\{-(a+b)^2+\frac{b^2-ac^2}{b+c}\right\} B_u
 =-\frac{ac}{b}B_u.
\end{align*}
The last equality follows from $a+b+c=1$. This proves \eqref{generalB}.

Next put $v=sw$. At $s=0$ the common output is $x_b$. In place of the matrices $A,B$ in the proof of \eqref{mainR} we now have
\[
 A=J_1(k,a+b),\qquad B=J_2(l,b+c)J_1(1,l).
\]
The constant terms are $cI$ and $(b+c)(1-l)I=cI$. By \eqref{jone8} and \eqref{jtwo8} the coefficient of $\varepsilon^2R_u$ in $A-B$ is
\[
 k^2 f(c)-(1-l)l^2 f(b+c)-(b+c)f(1-l).
\]
For clarity, put $d=b+c$. The sum of the last two terms before subtraction is
\[
 \frac{c}{6d^2}\{b^2(1-d^2)+d^2-c^2\}
 =\frac{bc}{6}\left(\frac{2}{d}-b\right).
\]
Also $k^2f(c)=b^2c(1+c)/(6(a+b))$. The difference is therefore
\[
 \frac{bc}{3}\left(\frac{b}{a+b}-\frac1{b+c}\right)
 =-\frac{abc(1+b)}{3(a+b)(b+c)}.
\]
Applying $d(\log_x)_{x_b}$ and comparing coefficients as in \eqref{limit8} proves \eqref{generalR}.

\end{proof}

For $a=b=c=1/3$ the constants are $H_{abc}=1/3$ and $C_{abc}=1/27$. We obtain the following generalization of Corollary~\ref{maincor}.

\begin{corollary}\label{rigidity}
Let $G$ be a reversible spray. Fix $a,b,c>0$ with $a+b+c=1$. The following conditions are equivalent.
\begin{enumerate}
\item The mixtures $P_{abc}$ and $Q_{abc}$ in \eqref{wgP} and \eqref{wgQ} agree for all sufficiently close triples.
\item The midpoint identity \eqref{midid} holds for all sufficiently close triples.
\item $B=0$ and $R=0$.
\item The spray is locally flat affine.
\item Around each point there are coordinates in which $\M(p,q,t)=(1-t)p+tq$ for all nearby $p,q$ and $0\le t\le1$.
\item For every $x$ and $0\ne u\in T_xN$, there is a neighborhood of $0$ in $T_xN$ such that, for each fixed $v$ in this neighborhood,
\[
 \Delta_x^{abc}(\varepsilon;u,v)=o(\varepsilon^3)\qquad(\varepsilon\downarrow0).
\]
\end{enumerate}
\end{corollary}
\begin{proof}
Clearly (1) implies (6). Suppose (6) holds. For each such $v$, divide \eqref{wexp} first by $\varepsilon^2$ and pass to the limit to obtain $\D_2^{abc}=0$. Then divide by $\varepsilon^3$ to obtain $\D_3^{abc}=0$. Thus both coefficients vanish as functions of $v$ near zero. By Theorem~\ref{weighted}, $B_u(w,w,w)=0$ and $R_u(w)=0$ for every $w$. Since $B_u$ is symmetric, the coefficient of $str$ in $B_u(z,z,z)$ with $z=se+tf+rg$ is $6B_u(e,f,g)$. Thus $B_u=0$. This proves (3).

If (2) holds, the two midpoint defects $\E_2$ and $\E_3$ of Section~5 vanish successively. Theorem~\ref{midrig} first gives affineness and then flatness. Thus (2) implies (4).

By Section~3, $B=0$ is equivalent to affineness. For an affine spray $R_y(w)=R(w,y)y$. By the polarization argument in Theorem~\ref{curvature}, these endomorphisms vanish for all $y\ne0$ precisely when the connection is flat. This proves the equivalence of (3) and (4).

Suppose (4) holds. On a small simply connected neighborhood, translate a basis at one point to obtain a parallel frame $E_1,\ldots,E_n$. Flatness makes this translation independent of the path. Since the connection has no torsion,
\[
 [E_i,E_j]=\nabla_{E_i}E_j-\nabla_{E_j}E_i=0.
\]
Thus the $E_i$ are coordinate vector fields in suitable local coordinates. In these coordinates the geodesic equation is $\ddot x^i=0$, proving (5). Finally (5) gives $ap+bq+cr$ for both mixtures in (1) and $(2p+q+r)/4$ for both sides of (2).
\end{proof}

If one weight vanishes and the other two are positive, both groupings reduce to the same two-point mixture for every spray. This explains the positivity assumption.

\subsection*{A formula involving only derivatives of midpoints}
Let $D_1m(a,b)$ and $D_2m(a,b)$ denote the derivatives of $m$ with respect to $a$ and $b$. At $a=b$ both are $I/2$ by the exponential formula in Section~2. Hence both are invertible for sufficiently close $a,b$ by continuity. Put
\[
 T_{a,b}:=(D_2m(a,b))^{-1}D_1m(a,b):T_aN\longrightarrow T_bN.
\]
For any $u\in T_aN$, the vector $v=T_{a,b}u$ is characterized by
\[
 D_1m(a,b)u=D_2m(a,b)v.
\]
Thus varying $a$ with velocity $u$ or varying $b$ with velocity $v$ gives the same velocity at the midpoint.

Put $c=m(p,q)$ and $d=m(p,c)$. Since $D_1m(p,q)$ maps $T_pN$ into $T_cN$, the map $T_{p,c}^{-1}D_1m(p,q)$ is an endomorphism of $T_pN$. Note that the two differentials defining $T_{p,c}$ take values in $T_dN$.

\begin{theorem}\label{midjac}
Let $\varepsilon\mapsto q_\varepsilon$ be a smooth curve with $q_0=p$ and initial velocity $y\ne0$. Denote by $I$ the identity of $T_pN$. Put $c_\varepsilon=m(p,q_\varepsilon)$. Then
\begin{equation}\label{directR}
 R_y=16\lim_{\varepsilon\downarrow0}
 \frac{T_{p,c_\varepsilon}^{-1}D_1m(p,q_\varepsilon)-\tfrac12 I}{\varepsilon^2}.
\end{equation}
In particular, $R=0$ if and only if $2D_1m(p,q)=T_{p,m(p,q)}$ for all sufficiently close distinct $p,q$.
\end{theorem}
\begin{proof}
First take $q_\varepsilon=\exp_p(\varepsilon y)$. Use a single parallel frame on the whole geodesic. In this frame the Jacobi equation has coefficient $\varepsilon^2R_y+O(\varepsilon^3)$. For $D_1\M$ the boundary values are $I,0$. Repeating the integral argument in Theorem~\ref{jacexp} with $1-s$ in place of $s$ gives
\[
 D_1\M(p,q_\varepsilon,t)
 =(1-t)I+\frac{\varepsilon^2}{6}\{(1-t)-(1-t)^3\}R_y+O(\varepsilon^3).
\]
At $t=1/2$ this yields
\[
 D_1m(p,q_\varepsilon)=\tfrac12 I+\tfrac{\varepsilon^2}{16}R_y+O(\varepsilon^3).
\]
On the first half of the geodesic, reparametrized on $[0,1]$, the velocity is divided by two. Since $R_y$ is homogeneous of degree two, the new Jacobi coefficient at $t$ is $K_\varepsilon(t/2)/4$. Hence both $D_1m(p,c_\varepsilon)$ and $D_2m(p,c_\varepsilon)$ have matrix
\[
 \tfrac12 I+\tfrac{\varepsilon^2}{64}R_y+O(\varepsilon^3).
\]
Write $A=D_1m(p,c_\varepsilon)$ and $B=D_2m(p,c_\varepsilon)$ in this frame. Since $B^{-1}$ stays bounded,
\[
 T_{p,c_\varepsilon}-I=B^{-1}(A-B)=O(\varepsilon^3).
\]
Thus multiplication by $T_{p,c_\varepsilon}^{-1}$ leaves the quadratic term of $D_1m(p,q_\varepsilon)$ unchanged. This proves \eqref{directR} in the chosen frame, and its left and right sides are endomorphisms of $T_pN$.

For a general curve write $q_\varepsilon=\exp_p(\varepsilon y_\varepsilon)$. Since $d(\exp_p)_0=I$, $y_\varepsilon\to y$. The estimates above are uniform for initial directions in a compact neighborhood of $y$ in the slit fiber, so the limit is unchanged. When $R=0$, the Jacobi equation in a parallel frame gives both midpoint derivatives exactly $I/2$ on every subsegment. The converse follows from \eqref{directR}.
\end{proof}

\begin{corollary}\label{onlymid8}
Let $p=x$, $q=\exp_x(\varepsilon u)$, $r=\exp_x(\varepsilon v)$ with $u\ne0$ and $v$ sufficiently close to zero. In the expansion
\begin{align*}
 &\log_x m(m(p,q),m(p,r))-\log_x m(p,m(q,r))\\
 &\qquad=\varepsilon^2\E_2(u,v)+\varepsilon^3\E_3(u,v)+O(\varepsilon^4)
\end{align*}
the intrinsic cubic coefficient satisfies
\[
 R_u(w)=-32\left.\frac{d}{ds}\E_3(u,sw)\right|_{s=0}.
\]
\end{corollary}
\begin{proof}
Here $m(p,r)=\exp_x(\varepsilon v/2)$. The proof of Lemma~\ref{uniformcubic} applies with $E_\varepsilon(v/2)$ as the moving input of the outer midpoint. The limiting nonconstant pairs are $(u/2,0)$, $(u,0)$ and $(0,u/2)$, and the common limiting output is $u/4$. Thus the remainder is again $O_{C^1(V)}(\varepsilon^4)$.

At $v=0$ the derivative in $r$ of the first mixture minus that of the second, in the same frame as above, is
\[
 \tfrac12 J_1(1/2,1/2)-J_2(1/2,1/2)J_1(1,1/2).
\]
Indeed $D_2m(x,x)=I/2$. By \eqref{jone8} and \eqref{jtwo8}, the first two half-segment matrices agree through order two and equal $I/2+\varepsilon^2 R_u/64+O(\varepsilon^3)$. The full-segment matrix equals $I/2+\varepsilon^2 R_u/16+O(\varepsilon^3)$. The difference above is therefore $-\varepsilon^2R_u/32+O(\varepsilon^3)$. As in the proof of \eqref{mainR}, apply the differential of $\log_x$ at $x_{1/4}$ and use $r'(0)=\varepsilon w$.
\end{proof}

\subsection*{Constant curvature}
For a Riemannian metric of constant sectional curvature $K$, let $\ell$ be the length of the reference segment. In a transverse parallel direction the Jacobi equation reduces to $f''+K\ell^2f=0$, with $f(0)=0$, $f(1)=1$. Hence the endpoint differential has transverse factor
\[
 f(t)=\begin{cases}
 \sin(\sqrt K\ell t)/\sin(\sqrt K\ell),&K>0,\\
 t,&K=0,\\
 \sinh(\sqrt{-K}\ell t)/\sinh(\sqrt{-K}\ell),&K<0.
 \end{cases}
\]
For positive curvature assume $\sqrt K\ell<\pi$. Strict concavity of sine and strict convexity of hyperbolic sine on the relevant intervals give $f(t)>t$ and $f(t)<t$, respectively, for interior $t$. The longitudinal factor is always $t$. Thus positive curvature amplifies transverse endpoint perturbations, while negative curvature reduces them, relative to parallel linear interpolation.

\section{Mixing and nonlinear holonomy}
In Section~7, we used parallel translation along a geodesic with respect to its velocity vector. Now let $c$ be an arbitrary curve on $N$. We shall show how to obtain the nonlinear parallel translation along $c$ directly from the mixing function.

In $\mathbb R^n$, let $\Phi_h(x,y)=x+hy$, where $h>0$. If we vary $x$ with velocity $u$ and keep $\Phi_h(x,y)$ fixed, then $y$ varies with velocity $-u/h$. For an arbitrary spray the same term occurs. We are interested in the limit after subtracting this term.

Let $\pi:TN\to N$ be the projection. For $h>0$ define $\Phi_h(x,y)=\exp_x(hy)$, which is determined by mixing through the inverse of $V$ in Section 2. Fix $(x,y)$ with $y\ne0$. For small $h$, the vertical derivative $D_y\Phi_h$, obtained by varying $y$ at fixed $x$, is invertible since it is $h\,d(\exp_x)_{hy}$. For $u=u^j\partial_{x^j}\in T_xN$ let $X_h\in T_{(x,y)}TN$ be determined by $d\pi(X_h)=u$ and $d\Phi_h(X_h)=0$. Thus the base point varies with velocity $u$ while the endpoint stays fixed to first order. The vertical and horizontal lifts of $u$ at $(x,y)$ are
\[
 u^V=u^i\partial_{y^i},\qquad
 u^H=u^j\left(\partial_{x^j}-N^i_j\partial_{y^i}\right).
\]
\begin{theorem}\label{holonomy}
The canonical horizontal lift of a spray is recovered from mixing by
\begin{equation}\label{horizontal}
u^H=\lim_{h\downarrow0}(X_h+h^{-1}u^V).
\end{equation}
Consequently mixing determines nonlinear parallel translation and the full curvature of the canonical nonlinear connection.
\end{theorem}
\begin{proof}
In local coordinates the geodesic flow gives $\Phi_h=x+hy-h^2G(x,y)+O(h^3)$, with the expansion valid also after differentiation in $(x,y)$ near a fixed slit vector. Hence
\[
D_x\Phi_h=I+O(h^2),\qquad D_y\Phi_h=h(I-hG_y+O(h^2)).
\]
In the coordinates $(x^i,y^i)$ write $X_h=(u,z_h)$. In this calculation $D_x$ differentiates the base coordinates with $y^i$ fixed and $I$ is the identity matrix. From $D_x\Phi_h\,u+D_y\Phi_h\,z_h=0$ we obtain
\[
 z_h=-h^{-1}(I+hG_y+O(h^2))(I+O(h^2))u
     =-h^{-1}u-G_yu+O(h).
\] Thus the limit in \eqref{horizontal} is $u^j\delta_j$, where
\[
\delta_j=\partial_{x^j}-N^i_j\partial_{y^i},\qquad N^i_j=G^i_{y^j}.
\]
This is the canonical horizontal lift. In particular, to transport $y_0$ along a curve $x(t)$ we solve
\[
 \dot y^i+N^i_j(x(t),y(t))\dot x^j=0,\qquad y(0)=y_0.
\]
The coefficients are evaluated at the vector being transported. The resulting map of $y_0$ need not be linear. If the base curve returns to its starting point, we can compare the final vector directly with $y_0$. For a fixed base point these return maps form the holonomy group, by concatenation and reversal of piecewise smooth paths. Indeed, on each compact coordinate piece, homogeneity gives $|\dot y|\le C|\dot x|\,|y|$. Integrating the corresponding bound on $|d\log |y|/dt|$ shows that a nonzero solution stays bounded and away from zero on that piece. Thus transport exists along the entire path and has inverse given by the reversed path.

For completeness, traverse a small coordinate parallelogram with sides $\varepsilon u,\varepsilon v,-\varepsilon u,-\varepsilon v$ based at $x$. Let $\mathcal P_\varepsilon$ denote its parallel translation. Put $X=u^j\delta_j$ and $Y=v^j\delta_j$, taking the components of $u,v$ constant in the chart. For a smooth function $f$ the pullback by the flow of $X$ for time $\varepsilon$ is $f+\varepsilon Xf+\varepsilon^2X^2f/2+O(\varepsilon^3)$. Multiplying the four expansions in the order $X,Y,-X,-Y$ leaves $f+\varepsilon^2(XY-YX)f+O(\varepsilon^3)$. Taking $f=y^i$ gives
\begin{equation}\label{loop}
\lim_{\varepsilon\downarrow0}\frac{\mathcal P_\varepsilon(y)-y}{\varepsilon^2}
=\mathcal R^i{}_{jk}(x,y)u^jv^k\partial_{x^i},
\end{equation}
where $[\delta_j,\delta_k]=\mathcal R^i{}_{jk}\partial_{y^i}$ and $\mathcal R^i{}_{jk}=\delta_kN^i_j-\delta_jN^i_k$. The vertical tangent space is identified with $T_xN$. In the usual spray convention $R^i{}_k=y^j\mathcal R^i{}_{jk}$, as one sees by substituting $N^i_j=G^i_{y^j}$ and $y^jN^i_j=2G^i$ into the bracket formula. Thus setting $u=y$ recovers the spray Riemann curvature. This convention agrees with $R_y(v)=R(v,y)y$ for affine connections.
\end{proof}

\section{Local Finsler metrizability}
Let $\M$ be a regular symmetric mixing function on $N$. By Theorem~\ref{correspondence}, $\M$ determines a unique reversible spray $G$. A natural question is whether there is a Finsler metric $F$ on $N$ whose geodesic spray is $G$.

Suppose that such a metric $F$ exists. Then the nonlinear parallel translation of $G$ along any curve preserves $F$. In particular, if we fix a point $o\in N$, the holonomy group at $o$ preserves the Minkowski norm $F_o$ on $T_oN$. We shall discuss the converse.

A Minkowski norm $F_o$ on $T_oN$ is positive and smooth off zero, positively homogeneous of degree one and strongly convex. The last condition means that the Hessian of $F_o^2/2$ is positive definite off zero. A Finsler metric is a smooth family of such norms, with smoothness required on $TN^\circ$. A spray is Finsler metrizable if it is the geodesic spray of such a metric. See \cite{Muzsnay,BucataruMuzsnay} for results on metrizability.
\begin{proposition}
On a connected domain, a spray is Finsler metrizable if and only if a Minkowski norm at one point is invariant under nonlinear holonomy and its parallel extensions are smooth and strongly convex. In particular, an R-flat spray is locally Finsler metrizable near each point.
\end{proposition}
\begin{proof}
Suppose first that $G$ is the geodesic spray of $F$. Put $L=F^2/2$. The Euler--Lagrange equations are
\[
 y^jL_{x^jy^k}-2G^iL_{y^iy^k}=L_{x^k}.
\]
Contracting with $y^k$ and using homogeneity gives $y^jL_{x^j}=2G^iL_{y^i}$. Differentiating this last equality in $y^k$ and using the preceding equations yields $L_{x^k}=N^i_kL_{y^i}$. Thus $\delta_k L=0$, which says precisely that $L$, and hence $F$, is constant along horizontal lifts. In particular all return maps preserve $F_o$.

Conversely, extend a holonomy-invariant norm by $F(x,y)=F_o(\mathcal P_c^{-1}y)$ along a path $c$ from $o$ to $x$. Indeed, for two paths $c,d$ from $o$ to $x$, the map $\mathcal P_d^{-1}\mathcal P_c$ is transport around a loop based at $o$. It preserves $F_o$, so $c$ and $d$ give the same value of $F(x,y)$. Positive homogeneity follows from that of parallel translation. By assumption this is a smooth strongly convex Finsler metric, and $\delta_j F=0$. To check that its spray is the given spray, set $L=F^2/2$. Since $\delta_j L=0$, we have $L_{x^j}=N^i_j L_{y^i}$. Differentiate in $y^k$ and contract with $y^j$ to obtain
\[
 y^jL_{x^jy^k}=y^j\frac{\partial N^i_j}{\partial y^k}L_{y^i}
       +y^jN^i_jL_{y^iy^k}.
\]
By homogeneity $y^jN^i_j=2G^i$. Differentiating in $y^k$ gives
\[
 N^i_k+y^j\frac{\partial N^i_j}{\partial y^k}=2N^i_k.
\]
The first term in the contraction above is therefore $L_{x^k}$, and we get
\[
 y^j L_{x^jy^k}-L_{x^k}=2G^i L_{y^iy^k}.
\]
These are the Euler--Lagrange equations for the given spray.

It remains to prove the local assertion. Write $\partial_j^v=\partial/\partial y^j$. The coefficients $\mathcal R^i{}_{jk}$ in \eqref{loop} are homogeneous of degree one. They satisfy
\[
 \partial_l^v\mathcal R^i{}_{jk}
 +\partial_j^v\mathcal R^i{}_{kl}
 +\partial_k^v\mathcal R^i{}_{lj}=0.
\]
Indeed, on expanding $\partial_l^v(\delta_k N^i_j)$ one obtains
$\delta_k\Gamma^i_{jl}-\Gamma^a_{kl}\Gamma^i_{ja}$. In the cyclic sum the terms cancel in pairs by symmetry of the two lower indices of $\Gamma$. Hence
\begin{align*}
 \partial_j^vR^i{}_k-\partial_k^vR^i{}_j
 &=2\mathcal R^i{}_{jk}+y^l\partial_l^v\mathcal R^i{}_{jk}
 =3\mathcal R^i{}_{jk}.
\end{align*}
If $R=0$, the horizontal fields $\delta_j$ therefore commute. On a small coordinate box, start at $(o,y)$ and follow the flows of $\delta_1,\ldots,\delta_n$ for the coordinate increments from $o$ to $x$. The base point is now $x$. Commutativity allows any one of the flows to be taken last, so the derivative with respect to $x^j$ of the resulting section is $\delta_j$. Its restriction to any path is therefore the unique horizontal lift with the prescribed initial value. In particular the final value is independent of the path. The box can be chosen uniformly over the unit sphere by compactness and extended to the slit fibers by homogeneity. Transport any Minkowski norm at $o$ by these flows. Smooth dependence on the initial vector gives smoothness off zero. The least eigenvalue of the fiber Hessian of $F_o^2/2$ has a positive minimum on the unit sphere. By continuity it remains positive on a smaller box, and homogeneity gives positivity on every nonzero vector. This proves the local assertion.
\end{proof}

\section{Examples}
In this section, we shall give some examples of mixing functions. We denote by $e_i$ the $i$th coordinate vector in $\mathbb R^n$ and by $\langle\ ,\ \rangle$ and $|\cdot|$ the Euclidean inner product and norm, respectively.

\begin{example}[Nonlinear interpolation in flat coordinates]
Let $\Phi:N\to U\subset\mathbb R^n$ be a coordinate diffeomorphism onto a convex domain. Put
\[
 \M(p,q,t)=\Phi^{-1}((1-t)\Phi(p)+t\Phi(q)).
\]
Differentiating $\Phi(\gamma(t))=(1-t)\Phi(p)+t\Phi(q)$ twice gives $D\Phi(\ddot\gamma)+D^2\Phi(\dot\gamma,\dot\gamma)=0$. Applying the inverse differential gives the connection coefficients in the original coordinates
\[
 \Gamma^i_{jk}=((D\Phi)^{-1})^i_a\partial_j\partial_k\Phi^a.
\] Both mixing identities hold, even when the mixing rule is nonlinear in the original coordinates. On the positive orthant, $\Phi^a(c)=(c^a)^k$, $k\ne0$, gives power means. The choice $\Phi^a(c)=\log c^a$ gives geometric means.
\end{example}
\begin{example}[A non-affine spray]
On $\mathbb R^2$ take $G(y)=((y^1)^4/((y^1)^2+(y^2)^2),0)$. It is smooth off zero, reversible and homogeneous of degree two. For $u=(1,0)$ and $v=(0,1)$, formula \eqref{D2} gives $18\D_2=(3+1/5-3/2-1/2,0)=(6/5,0)$. Hence $\D_2=(1/15,0)$. This example does not assume Finsler metrizability.
\end{example}
\begin{example}[Constant sectional curvature]\label{sphere}
For a Riemannian metric of constant sectional curvature $K$, $R(u,v)w=K(\langle v,w\rangle u-\langle u,w\rangle v)$. If $u,v$ are orthonormal, then $\D_3(u,v)=-K(u+2v)/54$. Thus the signed sectional curvature can be recovered as $K=-54\langle\D_3(u,v),u\rangle$.
On the unit sphere the short mixing curve is explicitly
\[
 \M(p,q,t)=\frac{\sin((1-t)\theta)}{\sin\theta}p+\frac{\sin(t\theta)}{\sin\theta}q,
\]
where $0<\theta=\arccos\langle p,q\rangle<\pi$. At $p=q$ take the constant curve. 
Take $p=e_1$, $q=e_2$ and $r=e_3$ on $S^2$. The first two midpoints are
\[
 m(p,q)=\frac{e_1+e_2}{\sqrt2},\qquad
 m(q,r)=\frac{e_2+e_3}{\sqrt2}.
\]
Each midpoint is perpendicular to the remaining point. Thus both arcs in the second step have length $\pi/2$. The first procedure travels one third of the way from $m(p,q)$ to $r$. The second travels two thirds of the way from $p$ to $m(q,r)$. The formula above gives
\begin{align*}
 P&=\cos(\pi/6)m(p,q)+\sin(\pi/6)r
   =(\sqrt6/4,\sqrt6/4,1/2),\\
 Q&=\cos(\pi/3)p+\sin(\pi/3)m(q,r)
   =(1/2,\sqrt6/4,\sqrt6/4).
\end{align*}
Thus $P\ne Q$, although the Berwald curvature vanishes. Note also that the transverse factor in the differential of the midpoint function is $1/(2\cos(\theta/2))$ on the unit sphere and $1/(2\cosh(\ell/2))$ in the hyperbolic space of curvature $-1$, where $\ell$ denotes the hyperbolic distance between the two points.
\end{example}
\begin{example}[Three mixing functions on a probability simplex]\label{simplex}
Consider the distributions on $n+1$ outcomes with all probabilities positive,
\[
 S=\{p=(p_0,\ldots,p_n): p_i>0,\ \textstyle\sum_{i=0}^n p_i=1\},\qquad n\ge2.
\]
We compare the mixture and exponential connections of information geometry with the Levi-Civita connection of the Fisher metric \cite{Nielsen}. The first two rules can be obtained from the same Kullback--Leibler divergence
\[
 D(p\Vert q)=\sum_{i=0}^n p_i\log\frac{p_i}{q_i}.
\]
Since $\log a\le a-1$ for $a>0$, we have $D(p\Vert q)\ge0$, with equality precisely when $p=q$.

First choose $z\in S$ to minimize $(1-t)D(p\Vert z)+tD(q\Vert z)$. Put $a=(1-t)p+tq$. The terms involving $z$ add up to $-\sum_i a_i\log z_i$. Thus the objective differs from $D(a\Vert z)$ by a constant independent of $z$. Its unique minimum occurs at
\[
 \M_{\rm m}(p,q,t)=a.
\]
This is ordinary linear mixing in probability coordinates.

Next reverse the arguments of the divergence. Put
\[
 Z=\sum_j p_j^{1-t}q_j^t,\qquad b_i=\frac{p_i^{1-t}q_i^t}{Z}.
\]
Direct substitution gives
\[
 (1-t)D(z\Vert p)+tD(z\Vert q)=D(z\Vert b)-\log Z.
\]
The minimizing distribution is now $\M_{\rm e}(p,q,t)=b$. To see why this second rule also gives $P=Q$ in \eqref{main}, use the coordinates $\theta_i(p)=\log(p_i/p_0)$, $1\le i\le n$. The factor $Z$ cancels in $b_i/b_0$, so that
\[
 \theta_i(b)=(1-t)\theta_i(p)+t\theta_i(q).
\]
For instance, let $p=(1,4,1)/6$ and $q=(4,1,1)/6$. The two midpoints are
\[
 \M_{\rm m}(p,q,1/2)=\frac1{12}(5,5,2),\qquad
 \M_{\rm e}(p,q,1/2)=\frac15(2,2,1).
\]
The midpoints differ, yet each rule is flat affine in its own coordinates.

Finally consider the Fisher metric
\[
 g_p(u,v)=\sum_{i=0}^n\frac{u_iv_i}{p_i},\qquad
 \sum_i u_i=\sum_i v_i=0.
\]
The map $\Psi(p)=2(\sqrt{p_0},\ldots,\sqrt{p_n})$ takes $S$ onto the positive part of the sphere of radius two. Since $d\Psi_p(u)_i=u_i/\sqrt{p_i}$, it preserves inner products. The Fisher midpoint is therefore obtained by taking the spherical midpoint and applying $\Psi^{-1}$. In coordinates it is
\[
 m_{\rm F}(p,q)_i=
 \frac{(\sqrt{p_i}+\sqrt{q_i})^2}{\sum_j(\sqrt{p_j}+\sqrt{q_j})^2}.
\]
Here the sectional curvature is $1/4$. For orthonormal $u,v$ at any $p$, Example~\ref{sphere} gives
\[
 \D_2(p;u,v)=0,\qquad \D_3(p;u,v)=-\frac{u+2v}{216}.
\]
Thus on the same simplex the mixture and exponential connections are both flat, although their midpoints are different. For the Fisher metric we have $B=0$ and $R\ne0$. In particular, $P\ne Q$ for the above choice of $u,v$ and all sufficiently small $\varepsilon>0$.
\end{example}

\begin{example}[Minkowski metrics]
For a Minkowski norm $F(y)$ on a vector space, the function $L=F^2/2$ is independent of $x$. The Euler--Lagrange equation reduces to $L_{y^iy^j}\ddot x^j=0$. Since the Hessian is positive definite, $\ddot x^j=0$. Its mixing operation is linear. Thus mixing alone cannot distinguish a Euclidean norm from a non-Euclidean Minkowski norm. In Corollary~\ref{maincor} it is the spray of the metric that is locally flat affine.
\end{example}

\begin{example}[Straight mixing paths with nonzero curvature]\label{loglaw}
Let $\phi(y)=(y^1)^3/|y|^2$ and $G^i=\phi(y)y^i$ on $\mathbb R^n$, $n\ge2$. The spray is reversible and non-affine. For $p\ne q$, put $d=q-p$ and $k=\phi(d)$. Since the acceleration is parallel to the velocity, write the geodesic as $p+s(t)d$. Then $s''+2k(s')^2=0$, with $s(0)=0$ and $s(1)=1$. If $k\ne0$, the second derivative of $e^{2ks(t)}$ vanishes. Interpolating its endpoint values $1$ and $e^{2k}$ gives
\[
\M(p,q,t)=p+\frac{\log(1+t(e^{2k}-1))}{2k}d,
\]
with the quotient interpreted as $t$ when $k=0$. Here $\phi$ is homogeneous of degree one. Let $\delta^i_j$ denote the Kronecker delta. Substituting $G^i=\phi y^i$ and $\phi_{y^j}y^j=\phi$ in the formula for $R^i{}_k$ in Section~\ref{secjac} gives
\[
 R^i{}_j=\phi^2\delta^i_j-\phi\phi_{y^j}y^i.
\]
In particular, at $y=e_1$ the curvature acts as the identity on transverse vectors. For $u=e_1,v=e_2$, \eqref{D2} gives $\D_2=(1/15,1/30,0,\ldots,0)$.
\end{example}
\begin{example}[R-flat non-affine mixing]\label{ratlaw}
Let $\phi$ be as in Example~\ref{loglaw}. Following \cite{ShenProjective}, we define $P$ near $x=0$ by $P=\phi(y+xP)$ and set $G^i=P y^i$. Here $P=P(x,y)$ denotes the projective factor. At $x=0$ the equation $s-\phi(y+xs)=0$ has the solution $s=\phi(y)$ and the derivative in $s$ is one. The implicit function theorem and compactness give a smooth branch for $|y|=1$ on a common ball about $x=0$. Extend it by positive homogeneity of degree one. Since $\phi$ is odd, uniqueness gives $P(x,-y)=-P(x,y)$, so the spray is reversible.

Put $z=y+xP$ and $D=1-x^j\phi_{y^j}(z)$. Shrinking the ball, we have $D>0$. Differentiating the defining equation gives
\[
 DP_{x^j}=P\phi_{y^j}(z),\qquad DP_{y^j}=\phi_{y^j}(z).
\]
Thus $P_{x^j}=PP_{y^j}$. Substituting $G^i=Py^i$ into the formula in Section~\ref{secjac}, we obtain
\[
R^i{}_k=(P^2-P_{x^j}y^j)\delta^i_k+(2P_{x^k}-PP_{y^k}-P_{x^jy^k}y^j)y^i
\]
and this expression vanishes. Indeed, $P_{x^j}y^j=P^2$ and differentiation in $y^k$ gives $P_{x^jy^k}y^j=PP_{y^k}$. At $x=0$ the function $G(0,y)$ is the same as in Example~\ref{loglaw}. Thus its second order defect at the origin is nonzero and the spray is non-affine.

 For $d=q-p\ne0$, set $k=P(p,d)$. Along the segment $p+sd$, the function $h(s)=P(p+sd,d)$ satisfies $h'=h^2$ by homogeneity. Thus $h(s)=k/(1-ks)$. The scalar equation is now $s''+2k(s')^2/(1-ks)=0$. Equivalently, $s'/(1-ks)^2$ is constant. Thus $s/(1-ks)$ is linear in $t$. Using $s(0)=0$ and $s(1)=1$ gives
\[
\M(p,q,t)=p+\frac{t}{1-(1-t)k}d.
\]
An explicit compatible Finsler metric is
\[
 F(x,y)=|y+xP|(1+x^jP_{y^j}).
\] To verify this, note that $1+x^jP_{y^j}=1/D$, so $F=|z|/D$. Put $H_k=\partial_{x^k}-P\partial_{y^k}$. Since $H_kP=0$, we have $H_k z=0$ and $H_kD=-\phi_{y^k}(z)$. Consequently
\[
 H_kF=\frac{|z|\phi_{y^k}(z)}{D^2}=FP_{y^k}.
\]
Now $N^i_k=P\delta^i_k+y^iP_{y^k}$. By Euler's identity $y^iF_{y^i}=F$, and hence $\delta_kF=H_kF-FP_{y^k}=0$. The computation in Section~9 proves compatibility. At $x=0$ we have $F=|y|$. Strong convexity persists on a small ball by compactness of the unit sphere. Since $P$ is odd in $y$, $F$ is reversible.

The second-order defect at the origin is $(1/15,1/30,0,\ldots,0)$, exactly as in the preceding example, but Theorem \ref{jacmix} gives $L_\varepsilon(t)=tI$ identically here. In the preceding example, at $y=e_1$, Theorem \ref{jacexp} gives a nonzero quadratic correction. Thus $R=0$ does not imply $\D_2=0$, even for reversible Finsler metrics.
\end{example}
\subsection*{A direct check of the curvature formula}
We give a calculation independent of the Jacobi equation. In Examples~\ref{loglaw} and \ref{ratlaw}, take $x=0$, $u=e_1$, $w=e_2$. Write $x_t=\exp_0(t\varepsilon e_1)=h(t\varepsilon)e_1$. The two functions $h$ are
\[
 h(z)=\frac{\log(1+2z)}{2},\qquad h(z)=\frac{z}{1+z},
\]
respectively. Indeed $h(0)=0$, $h'(0)=1$, and the scalar geodesic equations are $h''+2(h')^2=0$ and $h''+2(h')^2/(1-h)=0$.

On a straight segment the transverse component of the variation of $(1-\rho)p+\rho q$ is the weighted sum of the transverse endpoint velocities. The derivative of $\rho$ multiplies $q-p$, which is longitudinal. Use the weights of Theorem~\ref{weighted}. Set $h_j=h(j\varepsilon)$ for $j=b,k,l,1$. At $s=0$ both mixtures are $h_b e_1$. Vary $r(s)=\exp_0(\varepsilon s e_2)$. In the first grouping we move the initial point of the segment ending at $h_k e_1$. In the second we first move the initial point of the segment ending at $h_1e_1$, then the final point of the segment from $0$ to $h_l e_1$. Hence the transverse velocities divided by $\varepsilon$ are
\[
 1-\frac{h_b}{h_k},\qquad
 \frac{h_b}{h_l}\left(1-\frac{h_l}{h_1}\right),
\]
respectively. Reflection in the second coordinate preserves both sprays and fixes the reference segment, so the velocities have no other components. Their difference divided by $\varepsilon$ has second component
\[
 h_b\left(\frac1{h_b}-\frac1{h_k}-\frac1{h_l}+\frac1{h_1}\right).
\]
For the first law $1/h(z)=1/z+1-z/3+O(z^2)$. Since $1/b-1/k-1/l+1=0$, the singular terms cancel and so do the constants. The expression becomes
\[
 -\frac{b}{3}(b-k-l+1)\varepsilon^2+O(\varepsilon^3)
 =-C_{abc}\varepsilon^2+O(\varepsilon^3).
\]
For the second law $1/h(z)=1/z+1$, and the expression vanishes identically. Since $d(\log_0)_{x_b}$ tends to $I$, the intrinsic cubic variations are $-C_{abc}e_2$ and zero. For equal weights these are $-e_2/27$ and zero. This agrees with $R_{e_1}(e_2)=e_2$ and $R_{e_1}(e_2)=0$, respectively, even though the two sprays have the same nonzero quadratic defect at the origin.

Note that $G^i(0,y)$ are the same in Examples~\ref{loglaw} and \ref{ratlaw}. Hence the Berwald curvatures at the origin are the same. The Riemann curvatures at the origin are different since $R^i{}_k$ also involves derivatives of $G^i$ with respect to $x$.

\section{Mixing functions on a color space}
\subsection*{Physical states and observed colors}
Two samples may have the same color under given viewing conditions. If we mix each of them with a third sample in the same proportion, do the two mixtures have the same color?

Let $\widetilde N$ be the space of physical states and $N$ the space of observed colors. Denote by $\pi:\widetilde N\to N$ the map which assigns to each state its color. For example, two different spectra may give the same color under fixed viewing conditions. This phenomenon is called metamerism (see \cite{Koenderink}).

Let $\widetilde{\M}$ be a mixing function on $\widetilde N$. We would like to know under what condition there is a mixing function $\M$ on $N$ such that
\begin{equation}\label{quotient}
 \pi(\widetilde{\M}(a,b,t))=\M(\pi(a),\pi(b),t)?
\end{equation}
Suppose that $\pi(a)=\pi(a')$. By \eqref{quotient}, we must have
\[
 \pi(\widetilde{\M}(a,b,t))=\pi(\widetilde{\M}(a',b,t)).
\]
For linear mixing, it suffices to consider $t=1/2$. More precisely, we have the following theorem.

\begin{theorem}\label{descent}
Let $U$ be an open set in a finite dimensional real vector space $W$ and let $\pi:U\to N$ be a smooth submersion. Fix $a_0\in U$. The following conditions are equivalent after restriction to a sufficiently small convex neighborhood of $a_0$.
\begin{enumerate}
\item The color $\pi((a+b)/2)$ depends only on $\pi(a)$ and $\pi(b)$.
\item The subspace $\ker d\pi_a\subset W$ is independent of $a$.
\item There are local coordinates $\Phi$ on $N$ and a surjective linear map $L:W\to{\mathbb R}^{\dim N}$ such that $\Phi(\pi(a))=La$.
\end{enumerate}
In particular, the first condition suffices for \eqref{quotient} with $\widetilde{\M}(a,b,t)=(1-t)a+tb$. The induced mixing function is locally flat affine.
\end{theorem}
\begin{proof}
Restrict $U$ to a convex neighborhood of $a_0$ on which (1) holds. Since $\pi$ is a submersion, the tangent space of $\pi^{-1}(\pi(a))$ at $a$ is $\ker d\pi_a$. Given $w\in\ker d\pi_a$, choose a curve $a(s)$ in the fiber through $a$ with $a'(0)=w$. By (1) the color $\pi((a(s)+b)/2)$ is constant in $s$. Differentiating at $s=0$ gives $d\pi_{(a+b)/2}(w/2)=0$. Thus
\[
 \ker d\pi_a\subset\ker d\pi_{(a+b)/2}.
\]
Both spaces have dimension $\dim W-\dim N$, so equality holds. Interchanging $a,b$ gives (2).

Let $K$ denote the common kernel. Choose a surjection $L$ with kernel $K$ and shrink $U$ to a convex neighborhood. On each slice $(a+K)\cap U$ the differential of $\pi$ in every tangent direction vanishes. Thus $\pi=f\circ L$ on $U$. For clarity, choose a linear right inverse $J$ of $L$. Near $La_0$ we have $f(z)=\pi(a_0+J(z-La_0))$, so $f$ is smooth. Its differential is invertible since $d\pi_a$ is surjective and the dimensions agree. Taking $\Phi=f^{-1}$ locally proves (3). Finally,
\[
 \Phi(\pi((1-t)a+tb))=(1-t)\Phi(\pi(a))+t\Phi(\pi(b)).
\]
This proves (1) and the last assertion.
\end{proof}

\begin{example}
For additive light with fixed weights, linear tristimulus coordinates give a linear map from a finite dimensional model of spectra to color space. In the full rank case Theorem~\ref{descent} applies. A nonlinear change of color coordinates leaves this mixing locally flat.
\end{example}

\begin{example}
Consider positive tristimulus vectors and retain only the normalized coordinates $\pi(a)=a/\sigma(a)$, where $\sigma(a)=a^1+a^2+a^3$. Then $\ker d\pi_a={\mathbb R}a$ varies with $a$. Indeed, writing $p=\pi(a)$ and $q=\pi(b)$, we have
\[
 \pi((a+b)/2)=\frac{\sigma(a)p+\sigma(b)q}{\sigma(a)+\sigma(b)}.
\]
Replacing $a$ by $ca$, $c>0$, preserves $p$ but changes the right side when $p\ne q$ and $c\ne1$. Restricting the states to $\sigma=1$ restores ordinary affine mixing. This illustrates why the choice of state space precedes the question of curvature.
\end{example}

\subsection*{Perceptual midpoints}
By Theorem~\ref{descent}, if linear mixing induces a mixing function on the color space by a submersion, then $P=Q$ in \eqref{main} and the midpoint identity \eqref{midid} holds.

There is another way to define the midpoint of two colors. We show an observer two samples of colors $p$ and $q$ and ask the observer to choose a color which appears to be halfway between them. Denote this color by $m(p,q)$. It may be different from the color obtained by physically mixing the two samples in equal amounts. For a discussion of perceived color differences, see \cite{Bujack}.

Suppose that $m(p,q)$ is well defined for any two nearby colors. If $m$ is the midpoint function of a reversible spray, then for $c=m(p,q)$, by \eqref{cons} we have
\[
 m(m(p,c),m(c,q))=c.
\]
In fact, $m(p,c)$ and $m(c,q)$ divide the geodesic from $p$ to $q$ at $t=1/4$ and $t=3/4$, respectively. This gives a necessary condition on $m$. It does not by itself give a spray.

Now suppose that $m$ is induced by a reversible spray $G$. For any three nearby colors $p,q,r$, compare
\[
 m(m(p,q),m(p,r))\quad\hbox{and}\quad m(p,m(q,r)).
\]
By Corollary~\ref{maincor}, these two colors agree for all such triples if and only if there are local coordinates in which all the midpoints are arithmetic means.

If we want to determine $R$ alone, we may fix $p,q$ and vary $r$ about $p$ in \eqref{main}. At $r=p$ both mixtures give the same color. Thus we can compare their velocities at this point. By Corollary~\ref{exact8}, the velocities agree for all $p,q$ and all such variations if and only if $R=0$. This condition does not imply $B=0$.

In an experiment the same observer may choose slightly different midpoints on different occasions. It would be interesting to know how accurately one can determine the two curvatures from such observations.

If a color difference function $\rho$ is measured independently, one may also ask whether
\[
 F(p,y)=\lim_{s\downarrow0}\frac{\rho(p,c(s))}{s},
 \qquad c(0)=p,\quad \dot c(0)=y,
\]
exists independently of the curve and defines a Finsler metric. In that event one can compare its spray $G_F$ with the spray $G$ of the interpolation. Equality gives the same parametrized geodesics. The weaker condition $G_F^i-G^i=P(x,y)y^i$, with $P$ positively homogeneous of degree one, gives the same oriented paths. Indeed, for a $G$-geodesic $\gamma(t)$, choose an increasing parameter $t=t(s)$ satisfying $t''+2P(\gamma(t),\dot\gamma(t))(t')^2=0$. Substitution shows that $\gamma(t(s))$ is a $G_F$-geodesic. Interchange the sprays and replace $P$ by $-P$ for the converse. The examples in the preceding section show why the parametrization matters.

\subsection*{Color distributions on a manifold}
Let $(M,g)$ be a Riemannian manifold and $(N,h)$ a Riemannian color space. A distribution of colors on $M$ is given by a smooth map $C:M\to N$. For a curve $x=x(t)$ on $M$, the velocity of the color $C(x(t))$ is $dC_x(\dot x)$. Thus two curves with the same speed on $M$ may have quite different rates of change of color. For a related construction in image geometry, see \cite{Kimmel}.

Put $b=C^*h$, i.e., $b_x(u,v)=h_{C(x)}(dC_x(u),dC_x(v))$. Clearly $b$ is positive semidefinite. Using $g$ and $b$, we define a Finsler metric on $M$ as follows. For $y\in T_xM$, put
\[
F(x,y)=\big(g(y,y)^2+\lambda h(dC(y),dC(y))^2\big)^{1/4},\qquad \lambda>0.
\]
We verify strong convexity, including the case where $dC_x$ has a kernel. Put $A=g_x(y,y)$, $B=b_x(y,y)$, $s=B/A$ and $f(s)=\sqrt{1+\lambda s^2}$. Here $A$ and $B$ are scalar quadratic forms. Then $F^2=Af(s)$. Write $a_i=g_{ij}y^j$ and $b_i=b_{ij}y^j$. Differentiating once gives
\[
 s_{y^i}=\frac{2}{A}(b_i-sa_i),\qquad
 \tfrac12(F^2)_{y^i}=(f-sf')a_i+f'b_i.
\]
Differentiating again, we obtain the fundamental tensor $g^F_{ij}=\tfrac12(F^2)_{y^iy^j}$ of $F$,
\[
 g^F_{ij}=(f-sf')g_{ij}+f'b_{ij}+\frac{2f''}{A}(b_i-sa_i)(b_j-sa_j),
\]
where primes denote derivatives of $f$ with respect to $s$. We have
\[
 f-sf'=\frac1{\sqrt{1+\lambda s^2}},\quad
 f'=\frac{\lambda s}{\sqrt{1+\lambda s^2}},\quad
 f''=\frac{\lambda}{(1+\lambda s^2)^{3/2}}.
\]
Since $s\ge0$, the first term is positive definite and the other two are positive semidefinite, even at a critical point of $C$. The metric reduces to the original metric for constant color maps. Note that here we have fixed a metric $h$ on the color space.

\begin{proposition}
At a given point $x$, the above norm is Euclidean if and only if $(C^*h)_x$ is a nonnegative multiple of $g_x$. If $C^*h$ is parallel with respect to $g$ on $M$, the mixing function of $F$ coincides locally with that of $g$.
\end{proposition}
\begin{proof}
In a $g$-orthonormal eigenbasis of $C^*h$ let the eigenvalues be $\mu_i$. If $F^2$ is quadratic, invariance under independent sign changes implies that it is diagonal, with entries $\sqrt{1+\lambda\mu_i^2}$. Comparing the coefficients of $(y^i)^2(y^j)^2$ in $F^4$ for $i\ne j$ gives
\[
 \sqrt{(1+\lambda\mu_i^2)(1+\lambda\mu_j^2)}
 =1+\lambda\mu_i\mu_j.
\]
Squaring gives $\lambda(\mu_i-\mu_j)^2=0$. Hence all eigenvalues are equal. Conversely, if $b_x=\mu g_x$ then $F^2=(1+\lambda\mu^2)^{1/2}g_x(y,y)$ is quadratic.

If $C^*h$ is parallel, the Levi-Civita parallel translation of $g$ preserves both $A$ and $B$, hence $F$. Consequently the spray of $g$ satisfies $\delta_jF=0$. The computation in Section~9 shows that it is the geodesic spray of $F$ as well. The uniqueness of short geodesics now gives the same mixing function.
\end{proof}
For instance, on the Euclidean plane take $C(x^1,x^2)=(x^1,0,0)$ in Euclidean color space. Then $F^4=|y|^4+\lambda(y^1)^4$. The norm is non-Euclidean at every point, yet all its mixtures are ordinary affine combinations. Thus even a nonconstant color distribution can change the metric while leaving the entire mixing operation unchanged.

\bigskip
\noindent Zhongmin Shen

\noindent Department of Mathematical Sciences\\
Indiana University Indianapolis\\
Indianapolis, IN, USA

\noindent \texttt{zshen@iu.edu}
\end{document}